\documentclass[11pt, a4paper]{article}

\usepackage{amsmath, amssymb, amsthm, mathrsfs}
\usepackage{xcolor}
\usepackage{graphicx}
\usepackage{tikz}
\usetikzlibrary{calc}
\usepackage{booktabs, caption}
\usepackage{enumerate}
\usepackage{authblk}
\usepackage[noadjust]{cite}
\usepackage{CJK}
\usepackage[normalem]{ulem}
\usepackage{indentfirst}

\usepackage[colorlinks, linkcolor=blue, anchorcolor=green, citecolor=magenta]{hyperref}
\usepackage{cleveref}

\newtheoremstyle{mystyle}
{3pt}
{3pt}
{\itshape}
{}
{\bfseries}
{.}
{0.5em}
{\thmname{#1}\thmnumber{ #2}\thmnote{ {\normalfont(#3)}}}

\theoremstyle{mystyle}
\newtheorem{Theorem}{Theorem}[section]

\newtheorem{Lemma}[Theorem]{Lemma}

\newtheorem{Corollary}[Theorem]{Corollary}
\newtheorem{Proposition}[Theorem]{Proposition}

\theoremstyle{remark}

\newtheorem{Construction}{\bf Construction}

\theoremstyle{definition}

\theoremstyle{plain}

\numberwithin{equation}{section}

\begin{document}

\setcounter{page}{1}
\renewcommand{\thefootnote}{}
\newcommand{\remark}{\vspace{2ex}\noindent{\bf Remark.\quad}}
\renewcommand{\abovewithdelims}[2]{%
	\genfrac{[}{]}{0pt}{}{#1}{#2}}


	\def\qed{\hfill$\Box$\vspace{11pt}}

\title {\bf   A structure theorem for maximal cross-$t$-intersecting
	families of subspaces and its applications}

\author{Dehai Liu\thanks{E-mail: \texttt{liudehai@mail.bnu.edu.cn}}\   \textsuperscript{a}}
\author{Kaishun Wang\thanks{Corresponding author. E-mail: \texttt{wangks@bnu.edu.cn}}\ \textsuperscript{a}}
\author{Tian Yao\thanks{Corresponding author. E-mail: \texttt{tyao@hist.edu.cn}}\ \textsuperscript{b}}
\affil{ \textsuperscript{a} Laboratory of Mathematics and Complex Systems (Ministry of Education), School of
	Mathematical Sciences, Beijing Normal University, Beijing 100875, China}

\affil{ \textsuperscript{b} School of Mathematical Sciences, Henan Institute of Science and Technology, Xinxiang 453003, China}
\date{}

\openup 0.5\jot
\maketitle

\begin{abstract}
	
	Let $V$ be an $n$-dimensional vector space over a finite field. Suppose that  $\mathcal{F}$ and $\mathcal{G}$ are non-empty families of $k$-subspaces and
	$\ell$-subspaces of $V$, respectively.
	They are said to be cross-$t$-intersecting if $\dim(F\cap G)\geq t$ for any $F\in\mathcal{F}$ and $G\in\mathcal{G}$. 
	
	 In this paper, we determine all maximal cross-$t$-intersecting families with large sum of sizes for $n\geq k+\ell+1$. In particular, either the members of $\mathcal{F}$ share	 a common $(k-1)$-subspace or those of $\mathcal{G}$ share 	 a common $(\ell-1)$-subspace. Moreover, the bound of $n$ is best possible.

	 As an application, we  characterize  cross-$t$-intersecting families 	that maximize $|\mathcal{F}|+|\mathcal{G}|$ subject to
	$|\mathcal{F}|\geq 2$ and $|\mathcal{G}|\geq 2$, thereby obtaining 
	a sum version of the Hilton--Milner--Frankl theorem for vector spaces.

	\vspace{2mm}
	
	\
	

\end{abstract}

\section{Introduction}

The study of intersection problems for finite sets dates back
to the celebrated Erd\H{o}s--Ko--Rado theorem
\cite{Erdos-Ko-Rado-1961}.
Over the past several decades, these problems have attracted
considerable attention and led to many classical results;
see  \cite{Ahlswede-Khachatrian-1996, Ahlswede-Khachatrian-1997,Frankl-1976, Frankl-1978,Hilton-Milner-1967, Wilson-1984} for details.  Intersection problems also arise naturally in other mathematical structures, such as  vector spaces.

 Let $q$ be a prime power, and  $V$  an $n$-dimensional vector space over the finite field $\mathbb{F}_{q}$. Denote the family of all $k$-dimensional subspaces of $V$ by ${V\brack k}$.  A family $\mathcal F\subseteq{V\brack k}$ is \textit{$t$-intersecting} if
 $\dim(F\cap G)\ge t$ for all $F,G\in\mathcal F$. The Erd\H{o}s--Ko--Rado theorem for vector spaces
 \cite{Hsieh-1975,Frankl-Wilson-1986,Tanaka-2006} shows that if $n>2k$, then the largest $t$-intersecting families consist of  all
 $k$-subspaces containing a fixed $t$-subspace.  This characterization  leads to the problem of determining
 the  largest  $t$-intersecting families with no common $t$-subspace. The Hilton--Milner--Frankl theorem for vector spaces  \cite{Blokhuis-etal-2010,Cao-Lv-Wang-Zhou-2022,Dhaeseleer-2023, Liu-Lv-Wang-Wen-2026,WXY-2024-220, Wang-Xu-Zhang-2023} settles this problem.

A popular variant of the intersection problem  is the cross-intersection problem.	We say that two non-empty families $\mathcal{F}\subseteq {V\brack k}$ and $\mathcal{G}\subseteq {V\brack \ell}$ are \textit{cross-$t$-intersecting} if  $\dim(F\cap G)\geq t$ for any $F\in\mathcal{F}$ and $G\in\mathcal{G}$.  There is an extensive literature on  extremal problems 
involving 
cross-$t$-intersecting families. Results  can be found in
\cite{CLLW-2023-105688,LWY-2026-arXiv, Tokushige-2013,WL-2026-106127,WZ-2013-129,Yao-Liu-Wang-2025}. Among these results, we present  the following elegant theorem of Wang and Zhang, which is particularly relevant to our work.
\begin{Theorem}[{\cite[Theorem 1.4]{WZ-2013-129}}]\label{2612151}
	Let $\min\{k,\ell\}\geq t+1$  and $n\geq k+\ell-t+1$ be positive integers. Suppose that  $\mathcal{F}\subseteq {V\brack k}$ and $\mathcal{G}\subseteq {V\brack \ell}$ are cross-$t$-intersecting families.  If  $\left|\mathcal{F}\right|+\left|\mathcal{G}\right|$ takes the maximum value, then one of the following holds.
	\begin{itemize}
		\item[\normalfont(i)] ${n\brack k}\leq {n\brack \ell}$, $\mathcal{F}=\{F\}$ and $\mathcal{G}=\left\{G\in{V\brack \ell}: \dim(G\cap F)\geq t\right\}$ for some  $F\in{V\brack k}$. 
		\item[\normalfont(ii)] ${n\brack k}\geq {n\brack \ell}$, $\mathcal{F}=\left\{F\in{V\brack k}: \dim(F\cap G)\geq t\right\}$ and $\mathcal{G}=\{G\}$ for some  $G\in{V\brack \ell}$. 
	\end{itemize}
\end{Theorem}

In extremal problems, an optimal pair $(\mathcal{F},\mathcal{G})$ is
 typically maximal, i.e., adding any  extra $k$-subspace
to $\mathcal{F}$ or any  extra $\ell$-subspace to $\mathcal{G}$ would destroy the cross-$t$-intersecting property. This motivates us to study maximal
cross-$t$-intersecting families. In particular, if $k=t$, then all maximal cross-$t$-intersecting families are 
${M\brack t}$ and $\left\{G\in {V\brack \ell}: M\subseteq G\right\}$, 
where $M\leqslant V$ with $t\leq \dim(M)\leq \ell$. The general case $\min\{k,\ell\}\geq t+1$ is challenging. In this paper, we determine the maximal cross-$t$-intersecting families with large sum of sizes. To present our result, we introduce some notation.  Write 
$$h(n,k,\ell, t)={k-1\brack t}{n-t\brack \ell-t}-q{t\brack 1}{k-1\brack t+1}{n-t-1\brack \ell-t-1}.$$

\begin{Construction}\label{2611021} 
	 Suppose that $ M\in{V\brack m}$ and $ X\in{M\brack k-1}$. Denote
	\begin{equation*}
		\begin{aligned}
			\mathcal{A}(X, M;k)&=\left\{A\in{M\brack k}: X\subseteq A\right\},\ \mathcal{B}(X;\ell, t)=\left\{B\in {V\brack \ell}: \dim(B\cap X)\geq t\right\},\\ 
			\mathcal{C}(X,M;k,\ell, t)&=\left\{C\in{V\brack \ell}: \dim(C\cap X)=t-1, \ \dim(C\cap M)=m-k+t\right\}.
		\end{aligned}
	\end{equation*}
	Then families $\mathcal{A}(X, M;k)$ and $\mathcal{B}(X;\ell,t)\cup \mathcal{C}(X,M;k,\ell, t)$ are cross-$t$-intersecting.   
\end{Construction}

\begin{Theorem}\label{2611023}
	Let $\min\{k,\ell\}\geq t+1$ and $n\geq k+\ell+1$ be positive integers. Suppose that  $\mathcal{F}\subseteq {V\brack k}$ and $\mathcal{G}\subseteq {V\brack \ell}$ are maximal  cross-$t$-intersecting families.  If  $$\left|\mathcal{F}\right|+\left|\mathcal{G}\right|\geq  \max\{h(n,k,\ell,t), h(n,\ell,k,t)\},$$ then one of the following holds.
	\begin{itemize}
	\item[\normalfont(i)]  $\mathcal{F}=\mathcal{A}(X, M;k)$ and $\mathcal{G}=\mathcal{B}(X;\ell,t)\cup \mathcal{C}(X,M;k,\ell, t)$ for some  $M\in{V\brack m} $ and $ X\in{M\brack k-1}$, where $m\in\{k,k+1,\ldots,k+\ell-t,n\}$. 
	\item[\normalfont(ii)]  $\mathcal{F}=\mathcal{B}(Y;k,t)\cup \mathcal{C}(Y,W;\ell,k, t)$ and $\mathcal{G}=\mathcal{A}(Y, W;\ell)$ for some  $W\in{V\brack w} $ and $ Y\in{W\brack \ell-1}$, where $w\in\{\ell,\ell+1,\ldots,\ell+k-t,n\}$. 
\end{itemize}	
\end{Theorem}
We note here that the condition $n\geq k+\ell+1$ in this theorem is necessary. Suppose $n=k+\ell$ and $h(n,k,\ell,t)\geq h(n,\ell,k,t)$. Set $W\leqslant V$  with $\dim(W)=\ell+1$. Then $\mathcal{B}(W;k,t+1)$ and ${W\brack \ell}$ are maximal cross-$t$-intersecting families. Moreover, the sum of their sizes is greater than $h(n,k,\ell,t)$, and they are not of the form given  in Construction \ref{2611021}.

As an application of Theorem~\ref{2611023}, we solve
a natural extremal problem. Suppose that $\mathcal{F}\subseteq {V\brack k}$ and $\mathcal{G}\subseteq {V\brack \ell}$ are cross-$t$-intersecting.  Theorem \ref{2612151}  shows  that if $|\mathcal{F}|+|\mathcal{G}|$ is maximum, then one family is a singleton.  It must be $\mathcal{F}$ if
${n\brack k}<{n\brack \ell}$ and $\mathcal{G}$ if
${n\brack k}>{n\brack \ell}$, with either choice possible
in case of equality.
Inspired by this result, we consider the corresponding
Hilton--Milner--Frankl-type problem of maximizing the 
sum, subject to  families  not jointly contained in any such extremal families.
This condition is equivalent to
$|\mathcal{F}|\geq 2$ and $|\mathcal{G}|\geq 2$ when ${n\brack k}={n\brack \ell}$.  In fact, we prove  a more general result.

\begin{Theorem}\label{2611022}
	Let $\min\{k,\ell\}\geq t+1$  and $n\geq k+\ell-t+1$. Suppose that  $\mathcal{F}\subseteq {V\brack k}$ and $\mathcal{G}\subseteq {V\brack \ell}$ are cross-$t$-intersecting families with $\left|\mathcal{F}\right|\geq 2$ and $\left|\mathcal{G}\right|\geq 2$. If  $\left|\mathcal{F}\right|+\left|\mathcal{G}\right|$ takes the maximum value, then one of the following holds.
	\begin{itemize}
		\item[\normalfont(i)] ${n\brack k}\leq {n\brack \ell}$, $\mathcal{F}=\mathcal{A}(X, M;k)$ and $\mathcal{G}=\mathcal{B}(X;\ell,t)\cup \mathcal{C}(X,M;k,\ell, t)$ for some  $M\in{V\brack k+1} $ and $ X\in{M\brack k-1}$. 
		\item[\normalfont(ii)] ${n\brack k}\geq {n\brack \ell}$, $\mathcal{F}=\mathcal{B}(Y;k,t)\cup \mathcal{C}(Y,W;\ell,k, t)$ and $\mathcal{G}=\mathcal{A}(Y, W;\ell)$ for some  $W\in{V\brack \ell+1} $ and $ Y\in{W\brack \ell-1}$. 
		\item[\normalfont(iii)]$k=\ell=t+1$, $n\leq 2t+2$ and $\mathcal{F}=\mathcal{G}={Z\brack t+1}$ for some  $Z\in{V\brack t+2}$. 
		\item[\normalfont(iv)]  $k=\ell=t+1$, $n\geq 2t+2$ and $\mathcal{F}=\mathcal{G}=\mathcal{A}(T, V;t+1)$ for some  $T\in{V\brack t}$. 
	\end{itemize}
	Moreover, when $k=\ell=t+1$, cases \textnormal{(i)} and \textnormal{(ii)} can occur only when $n=2t+2$.
\end{Theorem}

In the remaining case ${n\brack k}\neq {n\brack \ell}$, we may assume by symmetry that
${n\brack k}<{n\brack \ell}$.
Then  $\mathcal{F}$ and $\mathcal{G}$ are not jointly contained in any
extremal families if and only if $|\mathcal{F}|\geq 2$.  The  extremal structures follow
directly from Theorem \ref{2611022}.

\begin{Corollary}\label{2612111}
	Let $\min\{k,\ell\}\geq t+1$, $n\geq k+\ell-t+1$ and ${n\brack k}<{n\brack \ell}$. Suppose that  $\mathcal{F}\subseteq {V\brack k}$ and $\mathcal{G}\subseteq {V\brack \ell}$ are cross-$t$-intersecting families with $\left|\mathcal{F}\right|\geq 2$. If  $\left|\mathcal{F}\right|+\left|\mathcal{G}\right|$ takes the maximum value, then one of the following holds.
	\begin{itemize}
		\item[\normalfont(i)]  $\mathcal{F}=\mathcal{B}(X;k,t)$ and $\mathcal{G}=\{X\}$ for some  $X\in{V\brack \ell}$. 
		\item[\normalfont(ii)]  $\mathcal{F}=\mathcal{A}(X, M;k)$ and $\mathcal{G}=\mathcal{B}(X;\ell,t)\cup \mathcal{C}(X,M;k,\ell, t)$ for some  $M\in{V\brack k+1} $ and $ X\in{M\brack k-1}$.  
	\end{itemize}
\end{Corollary}

We emphasize that the main problem considered in this paper
differs substantially from that studied in \cite{LWY-2026-arXiv}.
There we maximized $|\mathcal{F}|+|\mathcal{G}|$ under the
assumption that neither family has a common $t$-subspace.
Here we characterize all maximal cross-$t$-intersecting families with a large sum of sizes. In fact, the threshold in Theorem \ref{2611023} already
exceeds the maximum sum of sizes studied in 
\cite{LWY-2026-arXiv}. Thus, the two problems concern disjoint classes of families.

The rest of this paper is organized as follows. In Section \ref{s2}, we use combinatorial arguments to derive
several estimates needed for the main theorems.   Theorems \ref{2611023}  and  \ref{2611022} are  proved in Sections \ref{s3} and \ref{s4}.   For readability,   technical inequalities are proved in Appendix \ref{s5}.

\section{Combinatorial estimates}\label{s2}

	The sizes of the three families in Construction \ref{2611021}  depend  only on $n$, $k$, $\ell$, $t$ and $m$. Write $b(n,k,\ell,t)=|\mathcal{B}(X;\ell,t)|$ and
	$$s(n,k,\ell, t,m)=\left|\mathcal{A}(X, M;k)\right|+ |\mathcal{B}(X;\ell,t)\cup \mathcal{C}(X,M;k,\ell, t)|.$$
	We then conclude 
	\begin{equation}\label{2612083}
		s(n,k,\ell,t,m)=b(n,k,\ell,t)+q^{(k-t)(\ell-t+1)}{k-1\brack t-1}{n-m\brack k+\ell-m-t}+{m-k+1\brack 1}.
	\end{equation}

\begin{Lemma}\label{2612112}
	Let $\min\{k,\ell\}\geq t+1$ and $n\geq k+\ell-t+1$. If ${n\brack k}\leq {n\brack \ell}$, then $s(n,k,\ell,t,k+1)\geq s(n,\ell,k,t, \ell+1)$, with equality if and only if ${n\brack k}= {n\brack \ell}$.
\end{Lemma}
\begin{proof}
If $k=\ell$, then the equality is clear. Next, we may assume $k\neq \ell$. By double counting the  pairs $(F, G)\in{V\brack k}\times {V\brack \ell}$ with $\dim(F\cap G)\geq t+1$, we have 
$$b(n,k+1,\ell, t+1){n\brack k}=b(n,\ell+1, k,t+1){n\brack \ell}.$$ 
This implies $b(n,k+1,\ell,t+1)\geq b(n,\ell+1,k,t+1)$,
with strict inequality if ${n\brack k}<{n\brack \ell}$.
 Then it is sufficient to show 
\begin{equation}\label{2612131}
	s(n,k,\ell,t,k+1)-b(n,k+1,\ell, t+1)-q-1\geq s(n,\ell,k,t, \ell+1)-b(n,\ell+1, k,t+1)-q-1.
\end{equation}

For $i\geq t$ and $j\geq t+1$, write 
$$f(i)=\frac{{n-k-\ell+i\brack i-t}}{{i\brack t}}, \ \ g(j)=\frac{q^{j-t}{j-1\brack t-1}}{{j-1\brack t}}=\frac{{j\brack t}}{{j-1\brack t}}-1.$$
Let $F\in{V\brack k}$ and $X\in{F\brack k-1}$. By definition,  	$b(n,k,\ell,t)-b(n,k+1,\ell,t+1)$ is given by 	  $$\left|\left\{G\in{V\brack\ell}: \dim(G\cap X)=\dim(G\cap F)=t\right\}\right|
			=q^{(k-t)(\ell-t)}{k-1\brack t}{n-k\brack \ell-t}.$$
Similarly, we have 
$$	b(n,\ell,k,t)-b(n,\ell+1,k,t+1)=q^{(k-t)(\ell-t)}{\ell-1\brack t}{n-\ell\brack k-t}.$$
Then (\ref{2612083})  implies that the LHS and RHS of (\ref{2612131}) divided by $q^{(k-t)(\ell-t)}{k-1\brack t}{\ell-1\brack t}$ are 
$$
L:=\frac{{\ell\brack t}}{{\ell-1\brack t}}\cdot\frac{{n-k\brack \ell-t}}{{\ell\brack t}}+ \frac{q^{k-t}{k-1\brack t-1}}{{k-1\brack t}}\cdot\frac{{n-k-1\brack \ell-t-1}}{{\ell-1\brack t}}= f(\ell)+f(\ell)g(\ell)+f(\ell-1)g(k),
$$
 $$R:=\frac{{k\brack t}}{{k-1\brack t}}\cdot\frac{{n-\ell\brack k-t}}{{k\brack t}}+ \frac{q^{\ell-t}{\ell-1\brack t-1}}{{\ell-1\brack t}}\cdot\frac{{n-\ell-1\brack k-t-1}}{{k-1\brack t}}=f(k)+f(k)g(k)+f(k-1)g(\ell),$$
respectively. To prove (\ref{2612131}), we just need to show 
$$f(\ell)\geq f(k),\ \ f(\ell)\geq f(k-1), \ \ f(\ell-1)\geq f(k).$$
Note that 
$$\frac{f(i+1)}{f(i)}=\frac{q^{n-k-\ell+i+1}-1}{q^{i-t+1}-1}\cdot \frac{q^{i-t+1}-1}{q^{i+1}-1}=\frac{q^{n-k-\ell+i+1}-1}{q^{i+1}-1}.$$
Recall that ${n\brack k}\leq {n\brack \ell}$. If $k<\ell$, then $n\geq k+\ell$ and $f(i+1)\geq f(i)$ for any $i\geq t$. This implies 
$f(\ell)\geq f(\ell-1)\geq f(k)\geq f(k-1)$.  If $k>\ell$, then $n\leq k+\ell$ and $f(i+1)\leq f(i)$ for any $i\geq t$. Therefore, we get 
$f(\ell-1)\geq f(\ell)\geq f(k-1)\geq f(k)$. In either case, (\ref{2612131}) holds. 
\end{proof}

	\begin{Lemma}\label{2611025}
		Let $\min\{k,\ell\}\geq t+1$ and $n\geq k+\ell-t+1$. Then
 $$0\leq b(n,k,\ell,t)-h(n,k,\ell,t)\leq q^{3}{t+1\brack 2}{k-1\brack t+2}{n-t-2\brack \ell-t-2}.$$
	\end{Lemma}
	\begin{proof}
		Set $X\in {V\brack k-1}$.	If $k=t+1$, then $b(n,k,\ell,t)= h(n,k,\ell,t)$. Next,  we may assume that $k\geq t+2$. 
	 	For $i\geq t$, write 
		$$\mathcal{B}(i)=\left\{B\in{V\brack \ell}: \dim(B\cap X)=i\right\},\  \mathcal{M}(i)=\left\{(A,B)\in{X\brack i}\times{V\brack \ell}: A\subseteq B\right\}. $$

		By double counting  the sizes of $\mathcal{M}(t)$ and $\mathcal{M}(t+1)$, we have 
		$$\left|\mathcal{M}(t)\right|={k-1\brack t}{n-t\brack \ell-t}=\sum_{i\geq t}\left|\mathcal{B}(i)\right|{i\brack t},$$
		$$\left|\mathcal{M}(t+1)\right|={k-1\brack t+1}{n-t-1\brack \ell-t-1}=\sum_{i\geq t+1}\left|\mathcal{B}(i)\right|{i\brack t+1}.$$
   It follows that
	\begin{equation*}
		\begin{aligned}
			h(n,k,\ell,t)&=\left|\mathcal{M}(t)\right|-q{t\brack 1}\left|\mathcal{M}(t+1)\right|\\
			&=\left|\mathcal{B}(t)\right|+\left|\mathcal{B}(t+1)\right|+\sum_{i\geq t+2}\left|\mathcal{B}(i)\right|\left({i\brack t}-q{t\brack 1}{i\brack t+1}\right). 
		\end{aligned}
	\end{equation*}
Therefore, by $b(n,k,\ell,t)=\sum_{i\geq t}\left|\mathcal{B}(i)\right|$, we have 
$$b(n,k,\ell,t)-h(n,k,\ell,t)= \sum_{i\geq t+2}\left|\mathcal{B}(i)\right|\left(1-{i\brack t}+q{t\brack 1}{i\brack t+1}\right).$$
Note ${i\brack t}=\frac{q^{t+1}-1}{q^{i-t}-1}{i\brack t+1}\leq q{t\brack 1}{i\brack t+1}$ for any $i\geq t+2$. This implies $b(n,k,\ell,t)\geq h(n,k,\ell,t).$

Moreover, we know $1-{t+2\brack t}+q{t\brack 1}{t+2\brack t+1}=q^{3}{t+1\brack 2}$, and for each $i\geq t+3$ 
$$ q{t\brack 1}{i\brack t+1}=\frac{q(q^{t+2}-1)}{q^{i-t-1}-1}{t\brack 1}{i\brack t+2}\leq \frac{q(q^{t+2}-1)}{q^{2}-1}{t\brack 1}{i\brack t+2}\leq q^{3}{t+1\brack 2}{i\brack t+2}.$$
Consequently, we get
$$b(n,k,\ell,t)-h(n,k,\ell,t)\leq q^{3}{t+1\brack 2}\sum_{i\geq t+2}\left|\mathcal{B}(i)\right|{i\brack t+2}=q^{3}{t+1\brack 2}\left|\mathcal{M}(t+2)\right|.$$
It follows from $\left|\mathcal{M}(t+2)\right|={k-1\brack t+2}{n-t-2\brack \ell-t-2}$ that the other inequality holds.
	\end{proof}

Let $X, Y\in {V\brack k}$ with $\dim(X\cap Y)=s$. The size of $\mathcal{B}(X;\ell,t)\cap \mathcal{B}(Y;\ell,t)$ depends only on  $n$, $k$, $\ell$, $t$ and $s$. Write 
$$c(n,k,\ell,t, s)=|\mathcal{B}(X;\ell,t)\cap \mathcal{B}(Y;\ell,t)|.$$

\begin{Lemma}\label{2611082}
	Let $\min\{k,\ell\}\geq t$ and $n\geq \max\{k,\ell\}$. Then 
	$$c(n,k,\ell,t,s)\leq c(n,k,\ell,t,s+1) \ \ \textnormal{for any $\max\{0, 2k-n\}\leq s\leq k-1$.} $$
\end{Lemma}
\begin{proof}
	Let $X, Y\in {V\brack k}$ with $\dim(X\cap Y)=s$. Pick $x\in X$, $y\in Y$, $X_{1}\in {X\brack k-1}$ and $Y_{1}\in {Y\brack k-1}$    such that 
	$$X=\langle x\rangle\oplus X_{1},\ Y=\langle y\rangle\oplus Y_{1},\ X\cap Y= X_{1}\cap Y_{1}.$$
 	Set $X_{2}=\langle y\rangle\oplus X_{1}$,  $Y_{2}=\langle x\rangle\oplus Y_{1}$, 
	\begin{equation*}
		\begin{aligned}
			\mathcal{A}&=\left(\mathcal{B}(X;\ell,t)\cap \mathcal{B}(Y;\ell,t)\right)\setminus \left(\mathcal{B}(X;\ell,t)\cap \mathcal{B}(Y_{2};\ell,t)\right),\\
			\mathcal{B}&=\left(\mathcal{B}(X_{2};\ell,t)\cap \mathcal{B}(Y_{2};\ell,t)\right)\setminus \left(\mathcal{B}(X_{2};\ell,t)\cap \mathcal{B}(Y;\ell,t)\right),\\
			\mathcal{C}&=\left(\mathcal{B}(X;\ell,t)\cap \mathcal{B}(Y_{2};\ell,t)\right)\setminus \left(\mathcal{B}(X;\ell,t)\cap \mathcal{B}(Y;\ell,t)\right).
		\end{aligned}
	\end{equation*}
 The construction ensures $\dim(X_{2})=\dim(Y_{2})=k$.
 Note that $\langle x\rangle\oplus \left(X\cap Y\right)\subseteq X\cap Y_{2}$ and  $(X\cap Y_{2})+Y_{1}\subseteq Y_{2}$. The latter implies 
 $$\dim(X\cap Y_{2})=\dim((X\cap Y_{2})+Y_{1})+\dim((X\cap Y_{2})\cap Y_{1})-\dim(Y_{1})\leq \dim(X\cap Y_{1})+1=s+1.$$
 Consequently, we have  $\dim(X\cap Y_{2})=s+1$. To prove $c(n,k,\ell,t,s)\leq c(n,k,\ell,t,s+1)$, we just need to show $\left|\mathcal{A}\right|\leq \left|\mathcal{C}\right|$.
 
 Since $(X_{1}+Y_{1})\cap \langle x,y\rangle=\{0\}$,  there exists a linear automorphism $\sigma$ of $V$ such that $\sigma(x)=y$, $\sigma(y)=x$ and $\sigma\mid_{X_{1}+Y_{1}}$ is the identity map. It follows that 
 \begin{equation}\label{2611051}
 	\sigma(X)=X_{2},\ \sigma(Y)=Y_{2},\   \sigma(Y_2)=Y.
 \end{equation}
 For each $W\leqslant V$ with $Y_{2}\subseteq W$ and $y\notin W$,  fix a linear automorphism $\pi_{W}$ of $W$ such that 
 \begin{equation}\label{2611052}
 	\pi_{W}(Y_{1})=Y_{1}, \ \ \pi_{W}(W\cap X_{2})\subseteq W\cap X.
 \end{equation}
 In fact, one can check  $(W\cap X)\cap Y_{1}=(W\cap X_{2})\cap Y_{1}=X\cap Y$. Moreover, by $x\in W$, we have $W+X=W+X_{1}\subseteq W+X_{2}$. This together with the dimension formula yields $\dim(W\cap X)\geq \dim(W\cap X_{2})$. We can therefore choose a linear automorphism $\pi_{W}$ of $W$ such that  $\pi_{W}\mid_{Y_{1}}$ is the identity map and $\pi_{W}(W\cap X_{2})\subseteq W\cap X$, i.e., (\ref{2611052}) holds. 
 
 We now construct an injection from $\mathcal{A}$ to $\mathcal{C}$. Let $$\Phi_{\sigma}:\mathcal{A}\longrightarrow \mathcal{B},\ A\longmapsto \sigma(A).$$
 For each $A\in \mathcal{A}$, the identities in (\ref{2611051}) imply
 $$\dim(\sigma(A)\cap X_{2})=\dim(\sigma(A)\cap \sigma(X))=\dim(A\cap X)\geq t,$$
 $$\dim(\sigma(A)\cap Y_{2})=\dim(\sigma(A)\cap \sigma(Y))=\dim(A\cap Y)\geq t,$$
 $$\dim(\sigma(A)\cap Y)=\dim(\sigma(A)\cap \sigma(Y_{2}))=\dim(A\cap Y_{2})<t.$$
 Then $\sigma(A)\in \mathcal{B}$,  and $\Phi_{\sigma}$ is well-defined. Its injectivity follows
 from the bijectivity of $\sigma$.  Let 
 $$\Phi_{\pi}:\mathcal{B}\longrightarrow \mathcal{C},\ B\longmapsto \pi_{B+Y_{1}}(B).$$
 Choose $B\in\mathcal{B}$. Then $\dim(B\cap Y_{2})\geq t> \dim(B\cap Y)$. Since $Y_1\subseteq Y\cap Y_{2}$  and $Y=\langle y\rangle\oplus Y_{1}$, the dimension formula gives $$ \dim(B+Y_{1})\leq \dim(B+Y_{2})<\dim(B+Y)\leq \dim(B+Y_{1})+1.$$ It follows that $B+Y_{1}=B+Y_{2}$ and $\dim(B+Y)=\dim(B+Y_{1})+1$. Thus $Y_{2}\subseteq B+Y_{1}$ and $y\notin B+Y_{1}$.  Set $\overline{B}=\pi_{B+Y_{1}}(B)$. From the first identity in (\ref{2611052}), we obtain 
 \begin{equation}\label{2611081}
 	\overline{B}+Y_{1}=\pi_{B+Y_{1}}(B+Y_{1})=B+Y_{1}.
 \end{equation}
 Thus
 $\overline{B}+Y=B+Y$   and $ \overline{B}+Y_{2}=B+Y_{2}$, which implies 
 $$\dim(\overline{B}\cap Y)<t, \ \dim(\overline{B}\cap Y_{2})\geq t.$$
 The inclusion in (\ref{2611052}) yields
 $$\pi_{B+Y_{1}}(B\cap X_{2})=\overline{B}\cap \pi_{B+Y_{1}}((B+Y_{1})\cap X_{2})\subseteq \overline{B}\cap (B+Y_{1})\cap X=\overline{B}\cap  X.$$
 Then   $\dim(\overline{B}\cap  X)\geq \dim(B\cap X_{2})\geq t$. Hence  $\overline{B}\in \mathcal{C}$, and $\Phi_{\pi}$ is well-defined. Let $B_{1}, B_{2}\in\mathcal{B}$ with $\Phi_{\pi}(B_{1})=\Phi_{\pi}(B_{2})$. Equation (\ref{2611081}) gives $B_{1}+Y_{1}=B_{2}+Y_{1}=:W$,
 so $\pi_{W}(B_{1})=\pi_{W}(B_{2})$. We further conclude $B_{1}=B_{2}$ as $\pi_{W}$ is a bijection. This proves that $\Phi_{\pi}$ is injective. 
 
 In summary, the composition $\Phi_{\pi}\circ \Phi_{\sigma}: \mathcal{A}\longrightarrow \mathcal{C}$ is injective, as desired.
\end{proof}

Let $X, Y\leqslant V$ with $\dim(X)=x$, $\dim(Y)=y$ and $X\subseteq Y$. Denote 
$$\mathcal{D}(X, Y;\ell, t)=\left\{D\in{V\brack \ell}: \dim(D\cap X)\geq t \textnormal{ or } \dim(D\cap Y)\geq t+1\right\}. $$ The size of $\mathcal{D}(X, Y;\ell,t)$ depends only on  $n$,  $\ell$, $t$, $x$ and $y$. Write 
$$d(n,\ell,t, x, y)=|\mathcal{D}(X, Y;\ell,t)|.$$
With this notation, we have
\begin{equation}\label{2611211}
	d(n,\ell,t,k-1,k+1)-b(n,k,\ell,t)=q^{(k-t)(\ell-t+1)}{k-1\brack t-1}{n-k-1\brack \ell-t-1}, 
\end{equation}
\begin{equation}\label{2611212}
	d(n,\ell,t,k-1,k+1)-d(n,\ell,t, k-2,k+1)=q^{(k-t+1)(\ell-t+1)-2}{k-2 \brack t-1}{n-k-1 \brack \ell-t}. 
\end{equation}
In fact, let $P$, $X$ and $Y$ be subspaces  of $V$ with $\dim(Y)=k+1$, $X\in{Y\brack k-1}$ and $P\in {X\brack k-2}$. Then $\mathcal{B}(X;\ell,t)\subseteq \mathcal{D}(X,Y;\ell,t)$ and 
$$\mathcal{D}(X,Y;\ell,t)\setminus \mathcal{B}(X;\ell,t)=\bigcup_{H\in{Y\brack t+1},\ \dim(H\cap X)=t-1}\left\{D\in{V\brack \ell}: D\cap Y=H\right\}.$$
Therefore, we have (\ref{2611211}). Moreover, $\mathcal{D}(P, Y;\ell,t)\subseteq \mathcal{D}(X, Y;\ell,t)$ and
$$\mathcal{D}(X, Y;\ell,t)\setminus \mathcal{D}(P, Y;\ell,t)=\bigcup_{H\in {X\brack t},\ \dim(H\cap P)=t-1}\left\{D\in{V\brack \ell}: D\cap Y=H\right\}.$$
Consequently, (\ref{2611212}) holds.

\begin{Lemma}\label{2611083}
	Let  $\min\{k,\ell\}\geq t+1$ and $n\geq k+\ell-t+1$. Suppose that $\mathcal{F}\subseteq {V\brack k}$ and $\mathcal{G}\subseteq {V\brack \ell}$ are cross-$t$-intersecting. Set $X=\cap_{F\in\mathcal{F}}F$ and $M=\sum_{F\in\mathcal{F}}F$. If $\mathcal{F}$ is $(k-1)$-intersecting and $\dim(X)\leq k-2$, then $\dim(M)=k+1$ and 
	$\mathcal{G}\subseteq \mathcal{D}(X,M;\ell, t)$. 
\end{Lemma}
\begin{proof}
	By \cite[Remark (ii), Section 9.3]{BCN-1989}, each maximal clique
	in the Grassmann graph consists either of all $k$-dimensional subspaces  containing a fixed member of ${V\brack k-1}$, or of all
	$k$-dimensional subspaces contained in a fixed member of
	${V\brack k+1}$.  Since $\mathcal{F}$ is $(k-1)$-intersecting and $\dim(X)\leq k-2$, we know $\dim(M)=k+1$. This implies  $\mathcal{G}\subseteq \mathcal{D}(X,M;\ell, t)$. 
\end{proof}

\begin{Lemma}\label{2611085}
	Let  $\min\{k,\ell\}\geq t+1$ and $n\geq k+\ell-t+1$. Suppose that $\mathcal{F}\subseteq {V\brack k}$ and $\mathcal{G}\subseteq {V\brack \ell}$ are cross-$t$-intersecting. If $\dim(\cap_{F\in\mathcal{F}}F)\leq k-2$, then
	$$|\mathcal{G}|\leq d(n,\ell,t,k-2,k+1)+q^{(k-t+1)(\ell-t+1)-3}{k-2\brack t-1}{n-k-2\brack \ell-t-1}.$$
\end{Lemma}

\begin{proof}
	If $\mathcal{F}$ is $(k-1)$-intersecting, then   the desired result follows from Lemma \ref{2611083}. Assume henceforth that $\mathcal{F}$ is not $(k-1)$-intersecting. 
	
  Lemma \ref{2611082} gives $\left|\mathcal{G}\right|\leq c(n,k,\ell,t,k-2)$. 
	 Let $X, Y\in{V\brack k}$ with $\dim(X\cap Y)=k-2$. Pick  $M\in {X+Y\brack k+1}$ with $X\subseteq M$. Then $\dim(M\cap Y)=k-1$. In this proof, write 
	 $$\mathcal{A}=\left(\mathcal{B}(X;\ell,t)\cap \mathcal{B}(Y;\ell,t)\right)\setminus \mathcal{D}(X\cap Y, M;\ell, t),\ \mathcal{B}=\mathcal{D}(X\cap Y, M;\ell, t)\setminus \left(\mathcal{B}(X;\ell,t)\cap \mathcal{B}(Y;\ell,t)\right).$$
	 It is sufficient to show $$\left|\mathcal{A}\right|-\left|\mathcal{B}\right|\leq q^{(k-t+1)(\ell-t+1)-3}{k-2\brack t-1}{n-k-2\brack \ell-t-1}.$$

	 Pick $A\in\mathcal{A}$. Then $\dim(A\cap X\cap Y)\leq t-1$,  and  $\dim(A\cap X)=\dim(A\cap M)=t$. The latter implies $A\cap M=A\cap X$, so
	 $$A\cap Y\cap M=A\cap X\cap Y. $$ The dimension formula gives
	 \begin{equation*}
	 	\begin{aligned}
	 	t+1&= \dim(A\cap M)+1\geq \dim(A\cap (X+Y))\geq \dim((A\cap X)+(A\cap Y))\\
	 	   &= \dim(A\cap X)+\dim(A\cap Y)-\dim(A\cap X\cap Y)\geq t+1.
	 	\end{aligned}
	 \end{equation*}
	 Equality throughout implies 
	 $$A\cap (X+Y)=(A\cap X)+(A\cap Y),\ \dim(A\cap Y)=t,\ \dim(A\cap X\cap Y)=t-1.$$
	 For convenience, set $$\mathcal{H}=\left\{H_{1}+H_{2}: H_{1}\in{X\brack t},\ H_{2}\in {Y\brack t},\ H_{1}\cap  Y=H_{2}\cap M\in{X\cap Y\brack t-1}\right\}.$$
	 The preceding identities show that
	 $$\mathcal{A}\subseteq \bigcup_{H\in\mathcal{H}}\left\{A\in{V\brack \ell}: A\cap (X+Y)=H\right\}. $$
	 Since $\left|\mathcal{H}\right|\leq q^{2(k-t)-1}(q+1){k-2\brack t-1}$, we get
	 \begin{equation}\label{2611121}
	 	\left|\mathcal{A}\right|\leq (q+1) q^{(k-t+1)(\ell-t+1)-3}{k-2\brack t-1}{n-k-2\brack \ell-t-1}.
	 \end{equation}

	Pick $H\in {M\brack t+1}$ with $\dim(H\cap  Y)=t-1$. If $B\in{V\brack \ell}$ satisfies $B\cap (X+Y)=H$, then $B\in\mathcal{B}$. Hence
	$$\mathcal{B}\supseteq \bigsqcup_{H\in{M\brack t+1}, \ \dim(H\cap Y)=t-1 } \left\{B\in{V\brack \ell}: B\cap (X+Y)=H\right\}. $$
	It follows from ${k-2\brack t-1}\leq {k-1\brack t-1}$ that 
	$$\left|\mathcal{B}\right|\geq q^{(k-t+1)(\ell-t+1)-2}{k-1\brack t-1}{n-k-2\brack \ell-t-1}\geq q^{(k-t+1)(\ell-t+1)-2}{k-2\brack t-1}{n-k-2\brack \ell-t-1}.$$
	This together with (\ref{2611121})   yields the desired result. 
\end{proof}

\section{Proof of Theorem \ref{2611023}}\label{s3}

We begin this section with a few easily checked inequalities
that will be used repeatedly in subsequent calculations. 
	Let  $n\geq k\geq 1$. Then
		\begin{equation}\label{2604282}
		q^{n-k}\leq \frac{q^{n}-1}{q^{k}-1}\leq  \frac{q^{n-k+1}}{q-1}\leq q^{n-k+1}, \ \ q^{k(n-k)}\leq {n\brack k}\leq \frac{q^{k(n-k+1)}}{(q-1)^{k}}\leq q^{k(n-k+1)}.
	\end{equation}
Let $b\geq a\geq 0$. The geometric series formula gives
\begin{equation}\label{2611232}
	\sum_{i=a}^{b}\frac{1}{q^{i}}\leq  \sum_{i=a}^{b}\frac{1}{2^{i}}=\frac{1}{2^{a}}\left( 2-\frac{1}{2^{b-a}}\right). 
\end{equation}
This together with the Weierstrass product inequality yields 
\begin{equation}\label{2611233}
	\prod_{i=a}^{b}\left(1-\frac{1}{q^{i}}\right)\geq 1-	\sum_{i=a}^{b}\frac{1}{q^{i}}\geq 1-\frac{1}{2^{a}}\left( 2-\frac{1}{2^{b-a}}\right)=1-\frac{1}{2^{a-1}}+\frac{1}{2^{b}}.
\end{equation}
Moreover, we use the standard conventions  an empty sum is $0$ and an empty product is $1$.

\begin{Lemma}\label{2611251}
	Let  $\min\{k,\ell\}\geq t+1$, $(k,\ell)\neq (t+1, t+1)$, and $n\geq k+\ell+1$. Suppose that $\mathcal{F}\subseteq {V\brack k}$ and $\mathcal{G}\subseteq {V\brack \ell}$ are cross-$t$-intersecting with $\dim(\cap_{F\in\mathcal{F}}F)\leq k-2$. Then $\left|\mathcal{F}\right|+\left|\mathcal{G}\right|<\max\{h(n,k,\ell,t), h(n,\ell,k,t)\}$ if one of the following holds.
	\begin{itemize}
		\item[\normalfont(i)]$k=t+1$ and $\left|\mathcal{F}\right|\leq {\ell-t+1\brack 1}{t+1\brack 1}$.
		\item[\normalfont(ii)] $k\geq t+2$ and $\left|\mathcal{F}\right|\leq {\ell-t+1\brack 1}{n-t-1\brack k-t-1}$.
	\end{itemize}
\end{Lemma}
\begin{proof}
	For convenience, in this proof, write 
	$$D=q^{(k-t+1)(\ell-t+1)-2}{k-2 \brack t-1}{n-k-1 \brack \ell-t}.$$
	From (\ref{2611211}) and (\ref{2611212}), we obtain 
	\begin{equation*}
		\begin{aligned}
			&\ b(n,k,\ell, t)-d(n,\ell,t,k-2,k+1)\\
			=&\ d(n,\ell,t,k-1,k+1)- d(n,\ell,t,k-2,k+1)- d(n,\ell,t,k-1,k+1)+b(n,k,\ell,t)\\
			=&\ D- q^{(k-t)(\ell-t+1)}{k-1\brack t-1}{n-k-1\brack \ell-t-1}.
		\end{aligned}
	\end{equation*}
  Direct calculation shows that
	$$\frac{q^{(k-t)(\ell-t+1)}{k-1\brack t-1}{n-k-1\brack \ell-t-1}}{D}=\frac{(q^{k-1}-1)(q^{\ell-t}-1)}{q^{\ell-t-1}(q^{k-t}-1)(q^{n-k-\ell+t}-1)},$$
	$$ \frac{q^{(k-t+1)(\ell-t+1)-3}{k-2\brack t-1}{n-k-2\brack \ell-t-1}}{D}=\frac{q^{\ell-t}-1}{q(q^{n-k-1}-1)}.$$
	It follows from Lemma \ref{2611085}	 that
	\begin{equation}\label{2611215}
		\frac{b(n,k,\ell,t)-\left|\mathcal{G}\right|}{D}\geq 1-\frac{(q^{k-1}-1)(q^{\ell-t}-1)}{q^{\ell-t-1}(q^{k-t}-1)(q^{n-k-\ell+t}-1)}-\frac{q^{\ell-t}-1}{q(q^{n-k-1}-1)}.
	\end{equation}

	(i) Here $\ell-t\geq 2$ and $n-\ell-1\geq t+1$. Since $q^{n-t-2}-1\geq q^{\ell-t-1}(q^{t+1}-1)$, we have 
	$$ \frac{q(q^{t}-1)}{(q-1)(q^{n-\ell-1}-1)}+\frac{q^{\ell-t-1}}{q^{n-t-2}-1}\leq \frac{q(q^{t}-1)}{(q-1)(q^{t+1}-1)}+\frac{1}{q^{t+1}-1}=\frac{1}{q-1}.$$
	This together with $b(n,t+1,\ell,t)=h(n,t+1,\ell,t)$ and (\ref{2611215})   yields
$$			\frac{h(n,t+1,\ell,t)-\left|\mathcal{G}\right|}{D}\geq 1-\frac{q^{\ell-t}-1}{q^{\ell-t}(q-1)}\geq \frac{1}{q^{\ell-t}}.
$$
	Note that ${n-t-2\brack \ell-t}\geq {\ell\brack \ell-t}\geq {t+2\brack 2}$. The inequality (\ref{2604282})	 gives 
	\begin{equation*}
		\begin{aligned}
			\frac{\left|\mathcal{F}\right|}{D}\leq \frac{{\ell-t+1\brack 1}{t+1\brack 1}}{q^{2(\ell-t)}{t+2\brack 2}}=\frac{(q^{\ell-t+1}-1) }{q^{2(\ell-t)}(q-1)}\cdot\frac{q^{2}-1}{q^{t+2}-1}<\frac{1}{q^{\ell-1}}\leq \frac{1}{q^{\ell-t}}.  
		\end{aligned}
	\end{equation*}
	Comparing the two bounds, we conclude that $\left|\mathcal{F}\right|+\left|\mathcal{G}\right|<h(n,k,\ell,t)$, as desired.	
	
	(ii) 	We begin with an inequality used repeatedly in the proof. 
	\begin{equation}\label{2611221}
		\frac{b(n,k,\ell,t)-\left|\mathcal{G}\right|}{D}\geq \frac{1}{12}+\frac{19}{24\cdot 2^{\ell-t}}.
	\end{equation}
	By $k\geq t+2$, we have
	$$\frac{q^{k-1}-1}{q^{k-t}-1}=q^{t-1}+\frac{q^{t-1}-1}{q^{k-t}-1}\leq q^{t-1}+\frac{q^{t-1}-1}{q^{2}-1}=\frac{q^{t+1}-1}{q^{2}-1}.$$ 
	For the first fraction in (\ref{2611215}), the condition $n\geq k+\ell+1$ and (\ref{2611232}) lead to
	$$\frac{(q^{k-1}-1)(q^{\ell-t}-1)}{q^{\ell-t-1}(q^{k-t}-1)(q^{n-k-\ell+t}-1)}\leq \frac{q^{\ell-t}-1}{q^{\ell-t-1}(q^{2}-1)}=\frac{1}{q+1}\sum_{i=0}^{\ell-t-1}\frac{1}{q^{i}}\leq\frac{2}{3}\left(1-\frac{1}{2^{\ell-t}}\right).$$
   The inequality (\ref{2611232}) gives that the second fraction in (\ref{2611215}) is at most
	$$\frac{1}{q}\left(1-\frac{1}{\sum_{i=0}^{\ell-t}1/q^{i}}\right)\leq\frac{1}{2}\left(1-\frac{1}{2-1/2^{\ell-t}}\right)=\frac{1}{4}\left(1-\frac{1}{2^{\ell-t+1}-1}\right).$$
	This together with (\ref{2611215}) and $1-1/(2^{\ell-t+1}-1)\leq 1-1/2^{\ell-t+1}$ yields (\ref{2611221}). 
	
	Suppose $k\leq \ell$. We first give the following decomposition, which allows us to estimate the three terms separately. 
	$$ \frac{\left|\mathcal{F}\right|+\left|\mathcal{G}\right|-h(n,k,\ell,t)}{D}
	=\frac{\left|\mathcal{F}\right|}{D}
	-\frac{b(n,k,\ell,t)-\left|\mathcal{G}\right|}{D}
	+\frac{b(n,k,\ell,t)-h(n,k,\ell,t)}{D}.$$
	 Lemmas \ref{2611025} and \ref{2612141} imply 
		$$\frac{\left|\mathcal{F}\right|}{D}
		\leq \frac{{\ell-t+1\brack 1}{n-t-1\brack k-t-1}}{D}
		\leq \frac{1}{2^{\ell-t-1}+2},\ \
		\frac{b(n,k,\ell,t)-h(n,k,\ell,t)}{D}
		\leq \frac{q^{3}{t+1\brack 2}{k-1\brack t+2}{n-t-2\brack \ell-t-2}}{D}
		\leq \frac{1}{84}.$$
		Observe that 
	$1/(2^{\ell-t-1}+2)\leq (2^{\ell-t}+11)/(14\cdot 2^{\ell-t})$. It follows from (\ref{2611221}) that 
	$$\frac{\left|\mathcal{F}\right|+\left|\mathcal{G}\right|-h(n,k,\ell,t)}{D}\leq \frac{1}{14}+\frac{11}{14\cdot 2^{\ell-t}}
	-\frac{1}{12}-\frac{19}{24\cdot 2^{\ell-t}}+\frac{1}{84}=-\frac{1}{168\cdot 2^{\ell-t}}<0.$$
	This completes the proof of case $k\leq \ell$.

Suppose $\ell <k$. By (\ref{2611221}) and the definition of $b(n,k,\ell,t)$, we have 
$\left|\mathcal{G}\right|<b(n,k,\ell,t)\leq {k-1\brack t}{n-t\brack \ell-t}$. This together with $(q^{\ell-t+1}-1)/(q^{\ell-t}-1)\leq q+1$ and (\ref{2604282}) yields 
\begin{equation}\label{2611241}
	\begin{aligned}
		\frac{\left|\mathcal{G}\right|}{{\ell-1\brack t}{n-t\brack k-t}}< \frac{{k-1\brack t}{n-t\brack \ell-t}}{{\ell-1\brack t}{n-t\brack k-t}}=\prod_{i=0}^{k-\ell-1}\frac{(q^{\ell+i}-1)(q^{\ell-t+i+1}-1)}{(q^{n-k+i+1}-1)(q^{\ell-t+i}-1)}
		\leq \frac{(q+1)(q^{\ell}-1)}{q^{n-k+1}-1}.
	\end{aligned}
\end{equation}
By ${\ell-1\brack t}\geq  {\ell-t\brack 1}$,   the hypothesis of (ii) yields
\begin{equation}\label{2611242}
	\frac{\left|\mathcal{F}\right|}{{\ell-1\brack t}{n-t\brack k-t}}\leq  \frac{{\ell-t+1\brack 1}{n-t-1\brack k-t-1}}{{\ell-t\brack 1}{n-t\brack k-t}}=\frac{q^{\ell-t+1}-1}{q^{\ell-t}-1}\cdot\frac{q^{k-t}-1}{q^{n-t}-1}\leq \frac{q+1}{q^{n-k}}\leq \frac{q(q+1)}{q^{n-k+1}-1}.
\end{equation}
Moreover, Lemma \ref{2611213} combining with $q{t\brack 1}\leq q^{t+1}-1$ gives  
\begin{equation*}
	\begin{aligned}
		\frac{h(n,\ell,k,t)}{{\ell-1\brack t}{n-t\brack k-t}}\geq  1-\frac{q^{2}{t\brack 1}(q^{\ell-t-1}-1)}{(q^{t+1}-1)(q^{n-k+1}-1)}\geq \frac{q^{n-k+1}-q^{\ell-t}+q-1}{q^{n-k+1}-1}\geq \frac{(q+1)(q^{\ell}+q-1)}{q^{n-k+1}-1}.
	\end{aligned}
\end{equation*}
It follows from (\ref{2611241}) and (\ref{2611242}) that $\left|\mathcal{F}\right|+\left|\mathcal{G}\right|<h(n,\ell,k,t)$.
\end{proof}

Let $\mathcal{F}$ be a family  of subspaces of dimension at least $t$. A subspace $T$ of $V$ is called a \textit{$t$-cover} of $\mathcal F$ if $\dim(T\cap F)\geq t$ for all $F\in\mathcal{F}$. If such a subspace exists, then the \textit{$t$-covering number} $\tau_t(\mathcal F)$ of $\mathcal{F}$ is the minimum  dimension of a $t$-cover.

 We briefly explain how the main idea of our proof differs
from that in \cite{LWY-2026-arXiv}.
There, the proof relied primarily on counting the minimum
$t$-covers of families with small $t$-covering number.  This idea is embodied in the upper bound established in \cite[Corollary 2.5]{LWY-2026-arXiv}.  However, the difficulty in applying this upper bound   to the present problem is that, even for  non-extremal families, a single lower-order term  may exceed $\max\{h(n,k,\ell,t),h(n,\ell,k,t)\}$. We therefore adopt a different idea based on the key
combinatorial estimates  in Section \ref{s2}.

\begin{Proposition}[{\normalfont[\citen{WL-2026-106127}, Proposition 2.3]}]\label{2604154}
	Let  $\min\{k,  \ell\}\geq t+1$ and $n\geq k+\ell-t+1$. If $\mathcal{F}\subseteq {V\brack k}$ and $\mathcal{G}\subseteq {V\brack \ell}$ are cross-$t$-intersecting, then
	$$\left|\mathcal{F}\right|\leq {\tau_{t}(\mathcal{F})\brack t}{\ell-t+1\brack 1}^{\tau_{t}(\mathcal{G})-t}{n-\tau_{t}(\mathcal{G})\brack k-\tau_{t}(\mathcal{G})}.$$ 
\end{Proposition}

\begin{Lemma}\label{2612081}
	Let  $\min\{k,\ell\}\geq t+1$, $(k,\ell)\neq (t+1, t+1)$, and $n\geq k+\ell+1$. Suppose that $\mathcal{F}\subseteq {V\brack k}$ and $\mathcal{G}\subseteq {V\brack \ell}$ are cross-$t$-intersecting with $\dim(\cap_{F\in\mathcal{F}}F)\leq k-2$ and $\dim(\cap_{G\in\mathcal{G}}G)\leq \ell-2$. Then $\left|\mathcal{F}\right|+\left|\mathcal{G}\right|<\max\{h(n,k,\ell,t), h(n,\ell,k,t)\}$.
\end{Lemma}
\begin{proof}
	Here  $t\leq \tau_{t}(\mathcal{F})\leq \ell$ and $t\leq \tau_{t}(\mathcal{G})\leq k$. We divide the proof into the following cases.
	
	\medskip
	\noindent \textbf{Case 1.}  $\tau_{t}(\mathcal{F})=t$ or $\tau_{t}(\mathcal{G})=t$. 
	\medskip
	
	Suppose  $\tau_{t}(\mathcal{F})=\tau_{t}(\mathcal{G})=t$. This together with $\dim(\cap_{F\in\mathcal{F}}F)\leq k-2$ and $\dim(\cap_{G\in\mathcal{G}}G)\leq \ell-2$ implies $k\geq t+2$ and $\ell\geq t+2$. Then by (\ref{2604282}), we have
	 $$\frac{\left|\mathcal{F}\right|}{{\ell-1\brack t}{n-t\brack k-t}}\leq \frac{1}{{\ell-1\brack t}}\leq \frac{1}{{t+1\brack 1}}\leq \frac{1}{3}.$$
	Similarly, we know $\left|\mathcal{G}\right|\leq \frac{1}{3}{k-1\brack t}{n-t\brack \ell-t}$. We then conclude $$\left|\mathcal{F}\right|+\left|\mathcal{G}\right|\leq \frac{2}{3}\max\left\{{\ell-1\brack t}{n-t\brack k-t},\ {k-1\brack t}{n-t\brack \ell-t} \right\}.$$
	It follows from  Lemma \ref{2611213} that the desired result holds.
	
	For the remaining case, we may assume $\tau_{t}(\mathcal{F})=t$. Then $\tau_{t}(\mathcal{G})\geq t+1$. It follows from Proposition \ref{2604154} and Lemma \ref{2604157} that 
	$$\left|\mathcal{F}\right|\leq {\ell-t+1\brack 1}^{\tau_{t}(\mathcal{G})-t}{n-\tau_{t}(\mathcal{G})\brack k-\tau_{t}(\mathcal{G})}\leq {\ell-t+1\brack 1}{n-t-1\brack k-t-1}.$$
  The conditions   $\tau_{t}(\mathcal{F})=t$ and $\dim(\cap_{F\in\mathcal{F}}F)\leq k-2$ imply $k\geq t+2$.  Consequently, Lemma \ref{2611251} gives the desired result.
  
  \medskip
  \noindent \textbf{Case 2.} $(\tau_{t}(\mathcal{F}), \tau_{t}(\mathcal{G}))=(t+1,k)$ or  $(\tau_{t}(\mathcal{F}), \tau_{t}(\mathcal{G}))=(\ell,t+1)$. 
  \medskip
  
We consider the case $(\tau_{t}(\mathcal{F}), \tau_{t}(\mathcal{G}))=(t+1,k)$; the other case then follows  by symmetry. Proposition \ref{2604154} shows 
\begin{equation}\label{2611252}
	\left|\mathcal{F}\right|\leq {t+1\brack 1}{\ell-t+1\brack 1}^{k-t}.
\end{equation}
If $k=t+1$, then by Lemma \ref{2611251}, we know the required result holds. Suppose  $k\geq t+2$. 
By Lemma \ref{2604157}, we have 
${\ell-t+1\brack 1}{n-t-1\brack k-t-1}\geq {\ell-t+1\brack 1}^{k-t-1}{n-k+1\brack 1}$. 
This together with  $${n-k+1\brack 1}\geq {\ell+2\brack 1}\geq q^{t+1}{\ell-t+1\brack 1}\geq  {t+1\brack 1}{\ell-t+1\brack 1}$$
and (\ref{2611252}) yields $\left|\mathcal{F}\right|\leq {\ell-t+1\brack 1}{n-t-1\brack k-t-1}$. The desired result follows from Lemma \ref{2611251}.

  \medskip
\noindent \textbf{Case 3.} The remaining cases.
\medskip

By Lemma \ref{2611213} and its symmetric version, it is sufficient to show
\begin{equation}\label{2611261}
	\frac{\left|\mathcal{F}\right|}{{\ell-1\brack t}{n-t\brack k-t}}+	\frac{\left|\mathcal{G}\right|}{{k-1\brack t}{n-t\brack \ell-t}}\leq \frac{11}{12}.
\end{equation}
Note that   $\tau_{t}(\mathcal{F})\geq t+1$ and $\tau_{t}(\mathcal{G})\geq t+1$. Proposition \ref{2604154} and (\ref{2604282})   give
\begin{equation}\label{2611262}
	\frac{\left| \mathcal{G}\right|}{{k-1\brack t}{n-t\brack \ell-t}}\leq \frac{{\tau_{t}(\mathcal{G})\brack t}}{{k-1\brack t}} \prod_{i=0}^{\tau_{t}(\mathcal{F})-t-1}{k-t+1\brack 1}\frac{q^{\ell-t-i}-1}{q^{n-t-i}-1}\leq \frac{{\tau_{t}(\mathcal{G})\brack t}}{{k-1\brack t}} \left(\frac{{k-t+1\brack 1}}{q^{n-\ell}}\right)^{\tau_{t}(\mathcal{F})-t}.
\end{equation}
Similarly, we know 
\begin{equation}\label{2611263}
	\frac{\left|\mathcal{F}\right|}{{\ell-1\brack t}{n-t\brack k-t}}\leq \frac{{\tau_{t}(\mathcal{F})\brack t}}{{\ell-1\brack t}} \left(\frac{{\ell-t+1\brack 1}}{q^{n-k}}\right)^{\tau_{t}(\mathcal{G})-t}.
\end{equation}

\medskip
\noindent \textbf{Case 3.1.} $t+1\leq \tau_{t}(\mathcal{F})\leq \ell-1$ and $t+1\leq \tau_{t}(\mathcal{G})\leq k-1$.
\medskip

Since $n\geq k+\ell+1$, by (\ref{2604282}), we get ${\ell-t+1\brack 1}/q^{n-k}\leq 1/q^{t}$ and  ${k-t+1\brack 1}/q^{n-\ell}\leq 1/q^{t}$. 
Moreover, for any $t\leq i\leq \ell-2$ and $t\leq j\leq k-2$,  we know
$$\frac{{i\brack t}}{{\ell-1\brack t}}\leq \frac{{\ell-2\brack t}}{{\ell-1\brack t}}=\frac{q^{\ell-t-1}-1}{q^{\ell-1}-1}\leq \frac{1}{q^{t}}, \ \ \frac{{j\brack t}}{{k-1\brack t}}\leq \frac{1}{q^{t}}.$$
Therefore, 
if $\tau_{t}(\mathcal{F})\geq t+2$, or  $\tau_{t}(\mathcal{G})\geq t+2$, or $\tau_{t}(\mathcal{F})\leq  \ell-2$, or $\tau_{t}(\mathcal{G})\leq k-2$,  then  (\ref{2611262}) and (\ref{2611263}) imply $$\frac{\left|\mathcal{F}\right|}{{\ell-1\brack t}{n-t\brack k-t}}+	\frac{\left|\mathcal{G}\right|}{{k-1\brack t}{n-t\brack \ell-t}}\leq \frac{3}{4}.$$
The desired result holds. We now consider  the case
$\ell-1=\tau_{t}(\mathcal{F})=t+1=\tau_{t}(\mathcal{G})=k-1$. It follows from (\ref{2611262}) and (\ref{2611263}) that 
$$\frac{\left|\mathcal{F}\right|}{{t+1\brack t}{n-t\brack 2}}+	\frac{\left|\mathcal{G}\right|}{{t+1\brack t}{n-t\brack 2}}\leq  \frac{2{3\brack 1}}{q^{n-t-2}}=\frac{2}{q^{n-t-4}}+\frac{2}{q^{n-t-3}}+\frac{2}{q^{n-t-2}}\leq \frac{7}{8}.$$
Hence (\ref{2611261}) follows. 

\medskip
\noindent \textbf{Case 3.2.} $\tau_{t}(\mathcal{F})=\ell$ and $\tau_{t}(\mathcal{G})\geq t+2$, or $\tau_{t}(\mathcal{F})\geq t+2$ and $\tau_{t}(\mathcal{G})=k$.
\medskip

We may assume  $\tau_{t}(\mathcal{F})=\ell$ and $\tau_{t}(\mathcal{G})\geq t+2$. Other case  follows  by symmetry. The inequality  (\ref{2611232}) yields
$$\frac{{\ell-t+1\brack 1}}{q^{n-k}}\leq\frac{{\ell-t+1\brack 1}}{q^{\ell+1}}= \frac{1}{q^{t+1}}\sum_{i=0}^{\ell-t}\frac{1}{q^{i}}\leq \frac{1}{q^{t+1}}\left(2-\frac{1}{2^{\ell-t}}\right)\leq \frac{1}{q^{t}}\left(1-\frac{1}{2^{\ell-t+1}}\right).$$
Moreover, we have  $ (q^{\ell}-1)/(q^{\ell-t}-1)\leq q^{t}/(1-(1/q^{\ell-t}))\leq q^{t}/(1-(1/2^{\ell-t}))$. 
These two inequalities combining with (\ref{2611263}) and (\ref{2604282}) imply 
$$\frac{\left|\mathcal{F}\right|}{{\ell-1\brack t}{n-t\brack k-t}}\leq \frac{q^{t}}{1-(1/2^{\ell-t})}\cdot \frac{1}{q^{2t}}\left(1-\frac{1}{2^{\ell-t+1}}\right)^{2}=\frac{1}{q^{t}}\left(1+\frac{1}{2^{\ell-t+2}(2^{\ell-t}-1)}\right)\leq \frac{9}{16}. $$
Suppose $\tau_{t}(\mathcal{G})\leq k-1$. The first inequality in (\ref{2611262}) and (\ref{2604282})  give
$$	\frac{\left|\mathcal{G}\right|}{{k-1\brack t}{n-t\brack \ell-t}}\leq \frac{{k-t+1\brack 1}(q-1)}{q^{n-\ell+1}-1}=\frac{q^{k-t+1}-1}{q^{n-\ell+1}-1}\leq \frac{1}{q^{t+1}}\leq \frac{1}{4}.$$ 
Suppose $\tau_{t}(\mathcal{G})=k$. Then $k\geq t+2$. If $\ell=t+1$, then it reduces to Case 2.  If $\ell\geq t+2$, then by the first inequality in (\ref{2611262})  and (\ref{2604282}), we have
$$	\frac{\left|\mathcal{G}\right|}{{k-1\brack t}{n-t\brack \ell-t}}\leq\frac{q^{k}-1}{q^{k-t}-1}\cdot \frac{{k-t+1\brack 1}}{q^{n-\ell}} \cdot\frac{q^{k-t+1}-1}{q^{n-\ell+1}-1}\leq \frac{q^{t}}{1-(1/q^{k-t})}\cdot\frac{1}{q^{2t+1}}\leq \frac{1}{3}.$$
In each case, the inequality (\ref{2611261}) holds. This completes the proof.
\end{proof}

Lemma \ref{2612081} leads us to the next structural result,
which may be of independent interest.

\begin{Lemma}\label{2612072}
	Let $\min\{k,\ell\}\geq t+1$ and $n\geq k+\ell-t+1$. Suppose that $\mathcal{F}\subseteq {V\brack k}$ and $\mathcal{G}\subseteq{V\brack \ell}$ are maximal cross-$t$-intersecting families. If $\dim(\cap_{F\in\mathcal{F}}F)\geq k-1$, then 
	there exist  $M\leqslant V$ and $X\in{M\brack k-1}$, where $\dim(M)\in \{k, k+1,\ldots, k+\ell-t,n\}$, such that 
	$\mathcal{F}=\mathcal{A}(X, M;k)$ and $\mathcal{G}=\mathcal{B}(X;\ell,t)\cup \mathcal{C}(X,M;k,\ell, t)$.
\end{Lemma}
\begin{proof}
	Set $M=\sum_{F\in\mathcal{F}}F$ and $X\in{\cap_{F\in\mathcal{F}}F\brack k-1}$. Then $\mathcal{F}\subseteq \mathcal{A}(X,M;k)$.

	Suppose  $k\leq \dim(M)\leq k+\ell-t$. Pick $G\in\mathcal{G}$ with $\dim(G\cap X)<t$.  Then, for each $F\in \mathcal{F}$, we have 
	$$k\geq \dim(F\cap (X+G))\geq \dim(F\cap X)+\dim(F\cap G)-\dim(X\cap G)\geq k.$$
	This implies $\dim(G\cap X)=t-1$ and $M\subseteq X+G$.  We further conclude $M+G=X+G$ and $\dim(G\cap M)=\dim(M)+\dim(G)-\dim(X+G)=\dim(M)-k+t$. Therefore, we have 
	$G\in \mathcal{C}(X,M;k,\ell, t)$. It follows   that  $\mathcal{G}\subseteq \mathcal{B}(X;\ell,t)\cup \mathcal{C}(X,M;k,\ell, t)$. By the maximality of $\mathcal{F}$ and $\mathcal{G}$, the desired result holds. 
	
	Suppose  $\dim(M)\geq k+\ell-t+1$. Pick $G\in\mathcal{G}$. We have $X+G\subseteq F+G$ for $F\in\mathcal{F}$, which implies $\dim(X+G)\leq k+\ell-t$. Hence there exists $F_{1}\in\mathcal{F}$ such that $F_{1}\nsubseteq X+G$. Then 
	$$\dim(G\cap X)-\ell-k+1=-\dim(X+G)\geq 1-\dim(F_{1}+X+G)=1-\dim(F_{1}+G)\geq 1-k-\ell+t.$$
	This gives $\mathcal{G}\subseteq \mathcal{B}(X;\ell,t)=\mathcal{B}(X;\ell,t)\cup \mathcal{C}(X,M;k,\ell, t)$. Suppose for contradiction that $M\neq V$. Hence $F_{2}\notin\mathcal{F}$ for some $F_{2}\in{V\brack k}$ with $X\subseteq F_{2}$. We then know $\mathcal{F}\cup\{F_{2}\}$ and $\mathcal{G}$ are still cross-$t$-intersecting, a contradiction to the maximality of $\mathcal{F}$ and $\mathcal{G}$. Consequently, we obtain $\dim(M)=n$,  $\mathcal{F}=\mathcal{A}(X, M;k)$ and $\mathcal{G}=\mathcal{B}(X;\ell,t)\cup \mathcal{C}(X,M;k,\ell, t)$ due to the maximality.
\end{proof}

\begin{proof}[\textnormal{\textbf{Proof of Theorem \ref{2611023}}}] 
We first claim  $\dim(\cap_{F\in\mathcal{F}}F)\geq k-1$ or $\dim(\cap_{G\in\mathcal{G}}G)\geq \ell-1$.	If $(k,\ell)\neq (t+1,t+1)$, then by Lemma \ref{2612081}, the desired result holds.  Suppose  $k=\ell=t+1$.  Assume for contradiction that $\dim(\cap _{F\in\mathcal{F}}F)<t$ and $\dim(\cap _{G\in\mathcal{G}}G)<t$. By   \cite[Theorem  1.1 (iii)]{LWY-2026-arXiv}, we know $\left|\mathcal{F}\right|+\left|\mathcal{G}\right|\leq 2{t+2\brack 1}$. Note that $h(n,t+1, t+1,t)={n-t\brack 1}\geq {t+3\brack 1}>2{t+2\brack 1}$, a contradiction. Then $\dim(\cap _{F\in\mathcal{F}}F)\geq t$ or $\dim(\cap _{G\in\mathcal{G}}G)\geq t$. This claim holds. The required result follows from Lemma \ref{2612072}.
\end{proof}

\section{Proof of Theorem \ref{2611022}}\label{s4}

The first lemma in this section compares the sums of sizes of those cross-$t$-intersecting families in  Construction \ref{2611021}.

\begin{Lemma}\label{2612082}
	Let $\min\{k,\ell\}\geq t+1$, $(k,\ell)\neq (t+1, t+1)$ and $n\geq k+\ell-t+1$. Set $S=\max\{s(n,k,\ell,t,k+1), s(n,\ell,k,t,\ell+1)\}$. Then
	$$S>s(n,k,\ell,t,k+2)>\cdots>s(n,k,\ell,t,k+\ell-t),\ \ S>s(n,k,\ell,t,n).$$
\end{Lemma}
\begin{proof}
We begin by proving the first chain of inequalities.   For each $k+1\leq m\leq k+\ell-t-1$, by (\ref{2612083}), we have 
$$s(n,k,\ell,t,m)-s(n,k,\ell,t,m+1)=q^{(k-t)(\ell-t+1)+k+\ell-t-m}{k-1\brack t-1}{n-m-1\brack k+\ell-m-t}-q^{m-k+1},$$
which implies $s(n,k,\ell,t,m)>s(n,k,\ell,t,m+1)$ due to $(k-t)(\ell-t+1)+k+\ell-t-m>m-k+1$. Therefore, we get
$$S\geq s(n,k,\ell,t,k+1)>s(n,k,\ell,t,k+2)>\cdots> s(n,k,\ell,t,k+\ell-t).$$

We now show the second inequality.  The equality (\ref{2612083}) gives
\begin{equation*}
	s(n,k,\ell,t,k+1)-s(n,k,\ell,t,n)=q^{(k-t)(\ell-t+1)}{k-1\brack t-1}{n-k-1\brack \ell-t-1}-q^{2}{n-k-1\brack 1}.
\end{equation*}
Suppose $\ell\geq t+2$. Then $1\leq \ell-t-1\leq n-k-2$ implies
${n-k-1\brack \ell-t-1}\geq {n-k-1\brack 1}$. We further conclude $s(n,k,\ell,t,k+1)>s(n,k,\ell,t,n)$ due to $q^{(k-t)(\ell-t+1)}>q^{2}$. Suppose $\ell=t+1$ and $n\leq k+\ell$. Here ${n-k-1\brack 1}\leq {t\brack 1}={t\brack t-1}\leq {k-1\brack t-1}$.  It follows from $q^{2(k-t)}>q^{2}$ that $s(n,k,t+1,t,k+1)>s(n,k,t+1,t,n)$. 

Suppose $\ell=t+1$ and $n\geq k+\ell+1$. By the definition, we have
$$s(n,k,t+1, t,n)\leq {k-1\brack t}{n-t\brack 1}+{n-k+1\brack 1}.$$
The inequality (\ref{2604282}) implies 
\begin{equation*}
	\begin{aligned}
		q^{n-k}{n-t-1\brack k-t-1}\geq q^{n-k}{k+1\brack k-t-1}=q^{n-k}{k+1\brack t+2}\geq q^{n-t}{k-1\brack t}\geq {k-1\brack t}{n-t\brack 1}.
	\end{aligned}
\end{equation*}
Note that $k\geq t+2$. Then
$${n-t-1\brack k-t}\geq {n-k+1\brack 2}=\frac{q^{n-k}-1}{q^{2}-1}{n-k+1\brack 1}\geq {n-k+1\brack 1}.$$
Therefore, we know $$s(n,k,t+1,t,n)\leq 	q^{n-k}{n-t-1\brack k-t-1}+{n-t-1\brack k-t}={n-t\brack k-t}<s(n,t+1,k,t,t+2).$$
In summary, the inequality $s(n,k,\ell,t,n)<S$ holds. The desired result follows.
\end{proof}

To simplify the case analysis when $n=k+\ell$, we use the following proposition.

\begin{Proposition}\label{2611281}{\textnormal{(\cite[Proposition 1.3]{GIM-2023-2879}) }}
	Let $n=k+\ell$. Suppose that $\mathcal{F}\subseteq{V\brack k}$ and $\mathcal{G}\subseteq{V\brack \ell}$ are non-empty families. Set $N={n\brack k}$. Then 
	$$\frac{\left|\left\{(F, G)\in \mathcal{F}\times \mathcal{G}: \dim(F\cap G)=0\right\}\right|}{|\mathcal{F}||\mathcal{G}|}\geq \frac{q^{k\ell}}{N}\left(1-\sqrt{\frac{(N-\left|\mathcal{F}\right|)(N-\left|\mathcal{G}\right|)}{q^{n}\left|\mathcal{F}\right|\left|\mathcal{G}\right|}}\right).$$
\end{Proposition}

\begin{Lemma}\label{2611282}
	Let $\min\{k,\ell\}\geq t+1$, $(k,\ell)\neq (t+1,t+1)$ and $n=k+\ell$. Suppose that $\mathcal{F}\subseteq{V\brack k}$ and $\mathcal{G}\subseteq{V\brack \ell}$ are cross-$t$-intersecting families with $\dim(\cap_{F\in\mathcal{F}}F)\leq k-2$ and  $\dim(\cap_{G\in\mathcal{G}}G)\leq \ell-2$. 
	Then $\left|\mathcal{F}\right|+\left|\mathcal{G}\right|<\max\{s(n,k,\ell,t,k+1), s(n,\ell,k,t, \ell+1)\}$.
\end{Lemma}
\begin{proof}
By symmetry,	we may assume $\ell\geq k$. In this proof, write  $N={n\brack k}={n\brack \ell}$, 
	$$S=\max\{s(n,k,\ell,t,k+1), s(n,\ell,k,t, \ell+1)\},\ D(k,\ell)= q^{(k-t+1)(\ell-t+1)-2}{k-2 \brack t-1}{\ell-1 \brack t-1}. $$
Then Construction \ref{2611021} and (\ref{2611212})	 imply 
$$s(n,k,\ell,t,k+1)-q-1=d(n,\ell,t, k-1, k+1)=d(n,\ell,t,k-2,k+1)+D(k,\ell).$$
It follows from  Lemma \ref{2611085} and (\ref{2604282}) that 
\begin{equation}\label{2611291}
	\begin{aligned}
			\left|\mathcal{G}\right|&\leq d(n,\ell,t,k-2,k+1)+q^{(k-t+1)(\ell-t+1)-3}{k-2\brack t-1}{n-k-2\brack \ell-t-1}\\
			&=s(n,k,\ell,t,k+1)-q-1-D(k,\ell)+\frac{q^{\ell-t}-1}{q(q^{\ell-1}-1)}D(k,\ell)\\
			&\leq S-q-1-D(k,\ell)(1-1/q^{t}).
	\end{aligned}
\end{equation}
Similarly, we have 
\begin{equation}\label{2611292}
	\left|\mathcal{F}\right|\leq S-q-1-D(\ell,k)(1-1/q^{t}).
\end{equation}
We now divide our proof into the following two cases.

\medskip
\noindent \textbf{Case 1.} $q^{t}\geq 4$.
\medskip

By (\ref{2611291}) and (\ref{2611292}), it is sufficient to show 
\begin{equation}\label{2611293}
	\left|\mathcal{F}\right|<D(k,\ell)(1-1/q^{t})+q+1\ \  \textnormal{or}\ \  \left|\mathcal{G}\right|<D(\ell,k)(1-1/q^{t})+q+1.
\end{equation}

If $k-\tau_t(\mathcal{G})<\ell-\tau_t(\mathcal{F})$, then by
Proposition \ref{2604154} and Lemma \ref{2612061} (i) with
$a=\ell-\tau_t(\mathcal{F})$, $b=k-\tau_t(\mathcal{G})$ and $m=\ell$,
we have
\begin{equation*}
		|\mathcal{F}|
		\leq {\tau_t(\mathcal{F})\brack t}
		{n-\tau_t(\mathcal{G})\brack k-\tau_t(\mathcal{G})}
		{\ell-t+1\brack 1}^{\tau_t(\mathcal{G})-t}
		\leq \frac{1}{q^t}{\ell\brack t}{\ell-t+1\brack 1}^{k-t}.
\end{equation*}
If $k-\tau_t(\mathcal{G})\geq\ell-\tau_t(\mathcal{F})$, then by
Proposition~\ref{2604154} with the two families interchanged and
Lemma \ref{2612061} (i) with $a=k-\tau_t(\mathcal{G})$,
$b=\ell-\tau_t(\mathcal{F})$ and $m=k$, we have
\begin{equation*}
	\begin{aligned}
		|\mathcal{G}|
		\leq {\tau_t(\mathcal{G})\brack t}
		{n-\tau_t(\mathcal{F})\brack \ell-\tau_t(\mathcal{F})}
		{k-t+1\brack 1}^{\tau_t(\mathcal{F})-t}
		\leq {k\brack t}{k-t+1\brack 1}^{\ell-t}.
	\end{aligned}
\end{equation*}
Consequently, Lemma \ref{2612061} (ii)
with $a=k$ and $b=\ell$ gives
$|\mathcal{F}|\leq D(k,\ell)(1-1/q^t)$ in the first case.
In the second case, take $a=\ell$ and $b=k$.
Since $\ell\geq k$ and $\ell\geq t+2$, we obtain
$|\mathcal{G}|\leq D(\ell,k)(1-1/q^t)$.
Thus (\ref{2611293}) holds.

\medskip
\noindent \textbf{Case 2.} $(q,t)=(2,1)$ or $(q,t)=(3,1)$.
\medskip

In this case, we know 
$$S=N-q^{k\ell-1}(q+1)+q+1,\ \ D(k,\ell)=D(\ell,k)=q^{k\ell-2}.$$  For convenience, write 
$$U=N-q^{k\ell-1}(q+1)-q^{k\ell-2}(1-1/q^{t}).$$
It follows from (\ref{2611291}) and (\ref{2611292}) that $\left|\mathcal{F}\right|\leq U$ and $\left|\mathcal{G}\right|\leq U$. We further conclude $\left(U-\left|\mathcal{F}\right|\right)(U-\left|\mathcal{G}\right|)\geq 0$.   Proposition \ref{2611281} yields $(N-\left|\mathcal{F}\right|)(N-\left|\mathcal{G}\right|)\geq q^{n}\left|\mathcal{F}\right|\left|\mathcal{G}\right|$. Therefore, we have 
$$U\left(\left|\mathcal{F}\right|+\left|\mathcal{G}\right|-U\right)\leq \left|\mathcal{F}\right|\left|\mathcal{G}\right|\leq \frac{N(N-\left|\mathcal{F}\right|-\left|\mathcal{G}\right|)}{q^{k+\ell}-1}.$$
By routine computations, we get 
\begin{equation*}
	\left|\mathcal{F}\right|+\left|\mathcal{G}\right|\leq \frac{N^{2}+U^{2}(q^{k+\ell}-1)}{N+U(q^{k+\ell}-1)}.
\end{equation*}
Consequently, it is sufficient to show the RHS of the above inequality is less than $S$.  This is equivalent to 
\begin{equation}\label{2612071}
	N(N-S)<U(S-U)(q^{k+\ell}-1).
\end{equation}

The expressions of $S$, $U$ and $N$ imply 
$$\frac{N-S}{S-U}=\frac{(q^{k\ell-1}-1)(q+1)}{q^{k\ell-3}(q-1)+q+1}<\frac{q^{2}(q+1)}{q-1}.$$
From (\ref{2604282}), we obtain 
$$N={k+\ell\brack k} \geq  q^{(k-2)\ell}{\ell+2\brack 2}=q^{k\ell-4}\cdot \frac{(q^{4}-1/q^{\ell-2})(q^{3}-1/q^{\ell-2})}{(q^{2}-1)(q-1)}\geq q^{k\ell-4}{4\brack 2}.$$
It follows from $N-U=q^{k\ell-2}{3\brack 1}-q^{k\ell-3}$  that $$\frac{(q^{k+\ell}-1)U}{N}=(q^{k+\ell}-1)\left(1-\frac{N-U}{N}\right)\geq (q^{k+\ell}-1)\left(1-\frac{q^{k\ell-2}{3\brack 1}}{q^{k\ell-4}{4\brack 2}}\right)=\frac{q^{k+\ell}-1}{q^{2}+1}.$$
To prove (\ref{2612071}), we just need to show 
$$\frac{q^{2}(q+1)}{q-1}\leq\frac{q^{k+\ell}-1}{q^{2}+1}. $$
If $q=2$ and $k+\ell \geq 6$, or $q=3$ and $k+\ell\geq 5$, then a direct calculation establishes this inequality.
The remaining case is $(q,k,\ell)=(2,2,3)$. Substituting in (\ref{2612071}) gives $\left|\mathcal{F}\right|+\left|\mathcal{G}\right|<S$. This completes the proof.
\end{proof}

We are ready to prove Theorem \ref{2611022}. In fact, it suffices to prove this theorem for $n\geq k+\ell$.
The case $k+\ell-t+1\leq n<k+\ell$ follows by taking
orthogonal complements with respect to a non-degenerate
bilinear form on $V$, as in
\cite[Section 3]{Frankl-Wilson-1986}.

\begin{proof}[\textnormal{\textbf{Proof of Theorem \ref{2611022}}}]
	
Let $\mathcal{F}\subseteq {V\brack k}$	 and $\mathcal{G}\subseteq {V\brack \ell}$ be as in the assumption. Then they are maximal. By Construction \ref{2611021}, we have 
\begin{equation}\label{2612091}
	\left|\mathcal{F}\right|+\left|\mathcal{G}\right|\geq \max\{s(n,k,\ell,t,k+1), s(n,\ell,k,t,\ell+1)\}=:S.
\end{equation}

\medskip
\noindent \textbf{Case 1.} $(k,\ell)\neq (t+1, t+1)$.
\medskip	
	
Suppose first that $n\geq k+\ell+1$.
By (\ref{2612091}) and Lemma \ref{2611025}, we have
$|\mathcal{F}|+|\mathcal{G}|
\geq S\geq\max\{h(n,k,\ell,t),h(n,\ell,k,t)\}$.
Theorem \ref{2611023} then gives all possible structures of   $\mathcal{F}$ and $\mathcal{G}$.
If $n=k+\ell$, then the same conclusion follows from
(\ref{2612091}) and Lemmas \ref{2612072} and \ref{2611282}. Recall that $\left|\mathcal{F}\right|\geq 2$ and $\left|\mathcal{G}\right|\geq 2$. This together with  Lemma \ref{2612082} yields the fact that $\mathcal{F}$ and $\mathcal{G}$ are as   described  in (i)  or (ii).

Now suppose $n<k+\ell$.  	For each subspace $U$  of $V$, write $U^\perp$ for its orthogonal complement with respect to a fixed nondegenerate symmetric bilinear form on $V$.  Set $k_{1}=n-k$, $\ell_{1}=n-\ell$, $t_{1}=n-k-\ell+t$,
$$\mathcal{F}^{\perp}=\left\{ F^{\perp}:F\in\mathcal{F}\right\},\ \ \mathcal{G}^{\perp}=\left\{ G^{\perp}:G\in\mathcal{G}\right\}.$$
Then $\mathcal{F}^{\perp}\subseteq {V\brack k_{1}}$ and $\mathcal{G}^{\perp}\subseteq {V\brack \ell_{1}}$ are cross-$t_{1}$-intersecting families with $\left|\mathcal{F}^{\perp}\right|\geq 2$ and $\left|\mathcal{G}^{\perp}\right|\geq 2$. Moreover, we have $\min\{k_{1},\ell_{1}\}\geq t_{1}+1$, $(k_{1},\ell_{1})\neq (t_{1}+1,t_{1}+1)$ and $n\geq k_{1}+\ell_{1}+1$.  The discussion in the preceding paragraph shows that  	 $\mathcal{F}^{\perp}=\mathcal{A}(X, M;k_{1})$ and $\mathcal{G}^{\perp}=\mathcal{B}(X;\ell_{1},t_{1})\cup \mathcal{C}(X,M;k_{1},\ell_{1}, t_{1})$ for some  $M\in{V\brack k_{1}+1} $ and $ X\in{M\brack k_{1}-1}$, or 
$\mathcal{F}^{\perp}=\mathcal{B}(Y;k_{1},t_{1})\cup \mathcal{C}(Y,W;\ell_{1},k_{1},t_{1})$ and $\mathcal{G}^{\perp}=\mathcal{A}(Y, W;\ell_{1})$ for some  $W\in{V\brack \ell_{1}+1} $ and $ Y\in{W\brack \ell_{1}-1}$. If the former holds, then  $\mathcal{F}=(\mathcal{F}^{\perp})^{\perp}=\mathcal{A}(M^{\perp}, X^{\perp};k)$  and  $\mathcal{G}=(\mathcal{G}^{\perp})^{\perp}=\mathcal{B}(M^{\perp};\ell,t)\cup\mathcal{C}(M^{\perp}, X^{\perp};k,\ell, t)$, where $X^{\perp}\in{V\brack k+1}$ and $M^{\perp}\in{X^{\perp}\brack k-1}$.  Hence  $\mathcal{F}$ and $\mathcal{G}$ are as  described in (i). If the latter holds, then by a similar argument, we know  $\mathcal{F}$ and $\mathcal{G}$ are as described  in (ii). 

Moreover,  Lemma \ref{2612112}  and its symmetric version imply  (i) or (ii) holds under this case.

\medskip
\noindent \textbf{Case 2.} $k=\ell=t+1$.
\medskip

Note that  $\dim(\cap_{F\in\mathcal{F}}F)<t$ and $\dim(\cap_{G\in\mathcal{G}}G)<t$,  or $\dim(\cap_{F\in\mathcal{F}}F)\geq t$, or $\dim(\cap_{G\in\mathcal{G}}G)\geq t$.  It follows from  \cite[Theorem  1.1 (iii)]{LWY-2026-arXiv} and Lemma \ref{2612072} that the possible extremal families are as
 those described in (i)--(iv). The theorem follows by directly comparing the sum of sizes  for those families when $k=\ell=t+1$. 
\end{proof}

\medskip
\noindent{\bf Acknowledgment.}   K. Wang is supported by the National Natural Science Foundation of China (12131011,  12571347, 12671382) and Beijing Natural Science Foundation (1252010, 1262010). T. Yao is supported by   Natural Science Foundation of Henan Province (262300422621).

 \noindent{\bf Declaration on the use of AI.}\; The authors used AI tools to assist with improving the language and deriving some   technical inequalities. All AI-assisted revisions were reviewed and approved by the authors before being incorporated into the manuscript.

\appendix

\section{Technical inequalities}\label{s5}

This appendix collects several inequalities used in Sections \ref{s3} and \ref{s4}.

\begin{Lemma}\textnormal{([\citen{WL-2026-106127}, Lemma 4.3 (i)])}\label{2604157}
	Let  $\min\{k,  \ell\}\geq t$ and $n\geq k+\ell-t+1$. The function ${\ell-t+1\brack 1}^{m-t}{n-m\brack k-m}$ is strictly decreasing as $m\in \{t,t+1,\ldots, k\}$ increases. 
\end{Lemma}

\begin{Lemma}\label{2611213}
	Let $\min\{k,\ell\}\geq t+1$ and $n\geq k+\ell-t$. Then 	$$\frac{h(n,k,\ell,t)}{{k-1\brack t}{n-t\brack \ell-t}}\geq 1-\frac{q^{2}{t\brack 1}(q^{k-t-1}-1)}{(q^{t+1}-1)(q^{n-\ell+1}-1)}.$$
	Moreover, if $n\geq k+\ell+1$, then $h(n,k,\ell,t)> \frac{11}{12}{k-1\brack t}{n-t\brack \ell-t}$.
\end{Lemma}
\begin{proof}
 By (\ref{2604282}), we have 
	\begin{equation*}
		\frac{h(n,k,\ell,t)}{{k-1\brack t}{n-t\brack \ell-t}}=1-\frac{q{t\brack 1}(q^{k-t-1}-1)(q^{\ell-t}-1)}{(q^{t+1}-1)(q^{n-t}-1)}\geq 1-\frac{q^{2}{t\brack 1}(q^{k-t-1}-1)}{(q^{t+1}-1)(q^{n-\ell+1}-1)}.
	\end{equation*}
Moreover, suppose $n\geq k+\ell+1$. Then 
$$	\frac{h(n,k,\ell,t)}{{k-1\brack t}{n-t\brack \ell-t}}> 1-\frac{{t\brack1}}{q^{t+1}(q^{t+1}-1)}.$$
If $t=1$, then the RHS is at least $11/12$. If   $t\geq 2$, then the RHS is at least $1-1/(q(q^{t+1}-1))\geq 13/14$. This finishes the proof.
\end{proof}

\begin{Lemma}\label{2612141}
	Let $\ell\geq k\geq t+2$ and $n\geq k+\ell+1$. Then the following hold.
$$\frac{{\ell-t+1\brack 1}{n-t-1\brack k-t-1}}{{k-2\brack t-1}{n-k-1\brack \ell-t}}\leq \frac{q^{(k-t+1)(\ell-t+1)-2}}{2^{\ell-t-1}+2},\ \  \frac{{t+1\brack 2}{k-1\brack t+2}{n-t-2\brack \ell-t-2}}{{k-2\brack t-1}{n-k-1\brack \ell-t}}\leq \frac{q^{(k-t+1)(\ell-t+1)-5}}{84}.$$
\end{Lemma}
\begin{proof}
	We now prove the first inequality.  From (\ref{2604282}), we obtain 
		\begin{equation}\label{2612142}\frac{{\ell-t+1\brack 1}}{{n-k-1\brack \ell-t}}=\frac{{\ell-t+1\brack \ell-t}}{{n-k-1\brack \ell-t}}=\prod_{i=0}^{\ell-t-1}\frac{q^{\ell-t-i+1}-1}{q^{n-k-i-1}-1}\leq \frac{1}{q^{(\ell-t)(n-k-\ell+t-2)}}.
			\end{equation}
	The inequality (\ref{2611233}) implies 
		$$\prod_{i=0}^{k-t-2}\left(1-\frac{1}{q^{k-i-2}}\right)
		\geq  \left(1-\frac{1}{q}\right)
		\prod_{i=1}^{\ell-t-2}\left(1-\frac{1}{q^{i+1}}\right)
		\geq \frac{1}{2}\left(1-\frac{1}{2}
		+\frac{1}{2^{\ell-t-1}}\right)
		=\frac{1}{4}+\frac{1}{2^{\ell-t}}.$$
	 It follows that 
	$$\frac{{n-t-1\brack k-t-1}}{{k-2\brack t-1}}=\frac{{n-t-1\brack k-t-1}}{{k-2\brack k-t-1}}=\prod_{i=0}^{k-t-2}\frac{q^{n-t-i-1}-1}{q^{k-i-2}-1}\leq \frac{q^{(k-t-1)(n-k-t+1)}}{\prod_{i=0}^{k-t-2}(1-1/q^{k-i-2})}\leq \frac{q^{(k-t-1)(n-k-t+1)}}{1/4+1/2^{\ell-t}}.$$
	This together with (\ref{2612142}) yields 
	$$\frac{{\ell-t+1\brack 1}{n-t-1\brack k-t-1}}{{k-2\brack t-1}{n-k-1\brack \ell-t}}\leq\frac{q^{(k-t-1)(n-k-t+1)}}{q^{(\ell-t)(n-k-\ell+t-2)}(1/4+1/2^{\ell-t})}=\frac{q^{(k-t+1)(\ell-t+1)-2}}{q^{(\ell-k+1)(n-k-\ell)+t(\ell-t)}(1/4+1/2^{\ell-t})}.$$
	Notice that $q^{(\ell-k+1)(n-k-\ell)+t(\ell-t)}\geq 2^{\ell-t+1}$. Then the first inequality holds.
	
	Next, we prove the second inequality. If $k=t+2$, then ${k-1\brack t+2}=0$ and the desired result is clear. In the following, assume $k\geq t+3$. Then 
	\begin{equation}\label{2612143}
		\frac{{t+1\brack 2}{k-1\brack t+2}}{{k-2\brack t-1}}=\frac{(q^{k-1}-1)(q^{k-t-1}-1)(q^{k-t-2}-1)}{(q^{t+2}-1)(q^{2}-1)(q-1)}\leq \frac{q^{3k-2t-4}}{(q^{t+2}-1)(q^{2}-1)(q-1)}.
	\end{equation}
	Since ${n-t\brack \ell-t}=\frac{(q^{n-t}-1)(q^{n-t-1}-1)}{(q^{\ell-t}-1)(q^{\ell-t-1}-1)}{n-t-2\brack \ell-t-2}$, inequality (\ref{2604282}) gives
	$$\frac{{n-t-2\brack \ell-t-2}}{{n-k-1\brack \ell-t}}\leq \frac{1}{q^{2(n-\ell)}}\cdot \frac{{n-t\brack \ell-t}}{{n-k-1\brack \ell-t}}=\frac{1}{q^{2(n-\ell)}}\cdot\prod_{i=0}^{\ell-t-1}\frac{q^{n-t-i}-1}{q^{n-k-i-1}-1}\leq \frac{1}{q^{2(n-\ell)}} \cdot \frac{q^{(\ell-t)(k-t+1)}}{\prod_{i=0}^{\ell-t-1}(1-1/q^{n-k-i-1})}. $$
    Moreover, using (\ref{2611233}), we have
    $$\prod_{i=0}^{\ell-t-1}\left(1-\frac{1}{q^{n-k-i-1}}\right)\geq 1-\frac{1}{2^{n-k-\ell+t-1}}+\frac{1}{2^{n-k-1}}\geq \frac{1}{2}. $$ 
 Consequently, we get 
	${n-t-2\brack \ell-t-2}/{n-k-1\brack \ell-t}\leq 2\cdot q^{(k-t+1)(\ell-t)-2(n-\ell)}$.  It follows from (\ref{2612143}) that 
	$$\frac{{t+1\brack 2}{k-1\brack t+2}{n-t-2\brack \ell-t-2}}{{k-2\brack t-1}{n-k-1\brack \ell-t}}\leq\frac{2\cdot q^{3k-2t-4+(k-t+1)(\ell-t)-2(n-\ell)}}{(q^{t+2}-1)(q^{2}-1)(q-1)}=\frac{2\cdot q^{(k-t+1)(\ell-t+1)-5}}{q^{2(n-k-\ell)+t}(q^{t+2}-1)(q^{2}-1)(q-1)}.$$
	Observe that $q^{2(n-k-\ell)+t}(q^{t+2}-1)(q^{2}-1)(q-1)\geq 168$. The  second inequality follows. 
\end{proof}

\begin{Lemma}\label{2612061}
 The following hold.
\begin{itemize}
	\item[\normalfont(i)] If $m-t\geq a\geq b \geq 0$, then 	$${m-a\brack t}{m+b\brack b}\leq \frac{1}{q^{t(a-b)}}{m\brack t}{m-t+1\brack 1}^{b}.$$
	\item[\normalfont(ii)] If $q^{t}\geq 4$ and  $\min\{a,b\}\geq t+1$, then 
$$\frac{1}{q^{t}}{b\brack t}{b-t+1\brack 1}^{a-t} \leq \left(1-\frac{1}{q^t}\right)q^{(a-t+1)(b-t+1)-2}{a-2\brack t-1}{b-1\brack t-1}.$$
Moreover, if $a\geq b$ and $a\geq t+2$, the factor $1/q^{t}$ on the LHS may be omitted.
\end{itemize}

\end{Lemma}
\begin{proof}
 (i)	From (\ref{2604282}), we obtain 
	\begin{equation*}
		\begin{aligned}
			\frac{{m-a\brack t}{m+b\brack b}}{{m\brack t}}=\prod_{i=0}^{a-1}\frac{q^{m-t-i}-1}{q^{m-i}-1}\cdot \prod_{i=0}^{b-1}\frac{q^{m+i+1}-1}{q^{i+1}-1}\leq \frac{1}{q^{t(a-b)}}\left( \frac{q^{m-t+1}-1}{q^{m+1}-1}\cdot\frac{q^{m+1}-1}{q-1}\right)^{b}. 
		\end{aligned}
	\end{equation*}
	This completes the proof of (i). 
	
	(ii) For convenience, write 
	$$Q=\frac{{b\brack t}{b-t+1\brack 1}^{a-t}}{\left(1-1/q^{t}\right)q^{(a-t+1)(b-t+1)-2}{a-2\brack t-1}{b-1\brack t-1}}.$$ By $q^{t}\geq 4$ and $a\geq t+1$, we have
$$			Q=\frac{q(1-1/q^{b})(1-1/q^{b-t+1})^{a-t}}{(1-1/q^{t})^{2}(q-1)^{a-t}{a-2\brack t-1}}
			 \leq \frac{16q(1-1/q^{b-t+1})^{a-t}}{9(q-1)^{a-t}{a-2\brack t-1}}. $$
 It follows from  $16q/(9q-9)\leq 4\leq q^{t}$ that 
 the first assertion holds.

Now suppose that $a\geq b$ and $a\geq t+2$. If $q\geq 3$, then 
$(q-1)^{a-t}{a-2\brack t-1}\geq (q-1)(q^{t}-1)\geq 3(q-1)\geq 2q.$
If $q=2$ and $(t,a)\neq (2,4)$, then
${a-2\brack t-1}\geq 2^{(t-1)(a-t-1)}\geq 4=2q.$ 
If $(q,t,a)=(2,2,4)$, then 
$$\frac{16q(1-1/q^{b-t+1})^{a-t}}{9(q-1)^{a-t}{a-2\brack t-1}}=\frac{32}{27}\left(1-\frac{1}{2^{b -1}}\right)^{2}\leq \frac{49}{54}.$$
In summary, we know that $Q$ is at most $1$. The desired result holds.
\end{proof}

%
%


\begin{thebibliography}{00}

\bibitem{Ahlswede-Khachatrian-1996}
R. Ahlswede and L.H. Khachatrian, The complete nontrivial-intersection theorem for systems of finite sets, J. Combin. Theory Ser. A 76 (1996) 121--138.

\bibitem{Ahlswede-Khachatrian-1997}
R. Ahlswede and L.H. Khachatrian, The complete intersection theorem for systems of finite sets, European J. Combin. 18 (1997) 125--136.

\bibitem{Blokhuis-etal-2010}
A. Blokhuis, A. Brouwer, A. Chowdhury, P. Frankl, T. Mussche, B. Patkós and T. Szőnyi, A Hilton--Milner theorem for vector spaces, Electron. J. Combin. 17 (2010) \#R71.

\bibitem{BCN-1989}
A. Brouwer, A. Cohen and A. Neumaier, Distance-Regular Graphs, Springer-Verlag, Berlin, 1989.


\bibitem{CLLW-2023-105688}  M. Cao, M. Lu, B. Lv and K. Wang, $r$-cross $t$-intersecting families for vector spaces, J. Combin. Theory Ser. A 193 (2023) 105688.

\bibitem{Cao-Lv-Wang-Zhou-2022}
M. Cao, B. Lv, K. Wang and S. Zhou, Nontrivial $t$-intersecting families for vector spaces, SIAM J. Discrete Math. 36 (2022) 1823--1847.

\bibitem{Dhaeseleer-2023}
J. D'haeseleer, Hilton--Milner results in projective and affine spaces, Adv. Geom. 23 (2023) 1--24.

\bibitem{Erdos-Ko-Rado-1961}
P. Erd\H{o}s, C. Ko and R. Rado, Intersection theorems for systems of finite sets, Quart. J. Math. Oxf. (2) 12 (1961) 313--320.

\bibitem{Frankl-1976}
P. Frankl, The Erd\H{o}s--Ko--Rado theorem is true for $n = ckt$, in: Combinatorics, Vol. I, Proc. Fifth Hungarian Colloq., Keszthely, 1976, in: Colloq. Math. Soc. J\'{a}nos Bolyai, vol. 18, North-Holland, 1978, 365--375.

\bibitem{Frankl-1978}
P. Frankl, On intersecting families of finite sets, J. Combin. Theory Ser. A 24 (1978) 146--161.



\bibitem{Frankl-Wilson-1986}
P. Frankl and R. Wilson, The Erd\H{o}s--Ko--Rado theorem for vector spaces, J. Combin. Theory Ser. A 43 (1986) 228--236.

\bibitem{GIM-2023-2879} S.  Glasby, F. Ihringer and S. Mattheus, The proportion of non-degenerate complementary subspaces in classical spaces, Des. Codes Cryptogr. 91 (2023) 2879--2891.


\bibitem{Hilton-Milner-1967}
A. Hilton and E. Milner, Some intersection theorems for systems of finite sets, Quart. J. Math. Oxf. (2) 18 (1967) 369--384.

\bibitem{Hsieh-1975}
W. Hsieh, Intersection theorems for systems of finite vector spaces, Discrete Math. 12 (1975) 1--16.




\bibitem{Liu-Lv-Wang-Wen-2026}
D. Liu, B. Lv, K. Wang and J. Wen,
The complete nontrivial-intersection theorem for vector spaces,
arXiv:2610.04270.

\bibitem{LWY-2026-arXiv} D. Liu, K. Wang and T. Yao, Non-trivial cross-$t$-intersecting families for vector spaces with the maximum sum of sizes, 	arXiv: 2606.16637.

\bibitem{Tanaka-2006}
H. Tanaka, Classification of subsets with minimal width and dual width in Grassmann, bilinear forms and dual polar graphs, J. Combin. Theory Ser. A 113 (2006) 903--910.

\bibitem{Tokushige-2013}
N. Tokushige,
The eigenvalue method for cross $t$-intersecting families,
J. Algebraic Combin. 38 (2013) 653--662.

\bibitem{Wang-Xu-Zhang-2023}
J. Wang, A. Xu and H. Zhang, A Kruskal--Katona-type theorem for graphs: $q$-Kneser graphs, J. Combin. Theory Ser. A 198 (2023) 105766.

\bibitem{WZ-2013-129} J. Wang and H. Zhang, Nontrivial independent sets of bipartite graphs and cross-intersecting families, J. Combin. Theory  Ser. A 120 (2013) 129--141.

\bibitem{WXY-2024-220}
Y. Wang, A. Xu and J. Yang, A $t$-intersecting Hilton--Milner theorem for vector spaces, Linear Algebra Appl. 680 (2024) 220--238.



\bibitem{WL-2026-106127} J. Wen and B. Lv, On $r$-cross $t$-intersecting families for vector spaces with large product of sizes, J. Combin. Theory Ser. A 220 (2026) 106127.

\bibitem{Wilson-1984}
R.M. Wilson, The exact bound in the Erd\H{o}s--Ko--Rado theorem, Combinatorica 4 (1984) 247--257.

\bibitem{Yao-Liu-Wang-2025}
T. Yao, D. Liu and K. Wang,
More on $r$-cross $t$-intersecting families for vector spaces,
J. Combin. Theory Ser. A 213 (2025) 106031.
\end{thebibliography}
\end{document}